\pdfoutput=1
\documentclass[11pt,a4paper]{article}
\usepackage[T1,T2A]{fontenc}
\usepackage[utf8]{inputenc}
\usepackage[english,russian]{babel}
\usepackage{amsmath,amssymb,amsthm}
\usepackage[margin=24mm]{geometry}
\usepackage[hidelinks]{hyperref}
\usepackage{indentfirst}
\usepackage{graphicx}
\newtheorem{theorem}{\LocalTheorem}[section]
\newtheorem{lemma}[theorem]{\LocalLemma}
\newtheorem{proposition}[theorem]{\LocalProposition}
\newtheorem{corollary}[theorem]{\LocalCorollary}
\newtheorem{remark}[theorem]{\LocalRemark}
\numberwithin{equation}{section}
\newif\ifsubmission\submissiontrue

\ifsubmission\hypersetup{pdfauthor={Yevhenii Volynets},pdftitle={Recovery of iterated antiderivatives from noisy Chebyshev coefficients and boundary moments}}\fi
\makeatletter\def\@lbibitem[#1]#2{\@bibitem{#2}}\makeatother
\begin{document}
\selectlanguage{english}
\newcommand{\LocalTheorem}{Theorem}
\newcommand{\LocalLemma}{Lemma}
\newcommand{\LocalProposition}{Proposition}
\newcommand{\LocalCorollary}{Corollary}
\newcommand{\LocalRemark}{Remark}
\renewcommand{\proofname}{Proof}

\title{Recovery of iterated antiderivatives from noisy Chebyshev coefficients and boundary moments}
\author{}
\date{}
\maketitle
\begin{center}
  {\large Yevhenii Volynets}\\[4pt]
  {\small National University of Kyiv-Mohyla Academy, Ukraine}
\end{center}
\begin{abstract}
Integrating a function $q$ times from a fixed endpoint moves part of every high Chebyshev mode of its derivative of order $q$ into a polynomial whose coefficients are finitely many boundary moments. The contribution of the $k$th mode to the $j$th moment decays like $k^{-2j}$. For $q\ge3$ these few numbers, not the high modes, therefore limit the accuracy of recovery.

We recover a $q$-fold antiderivative in the uniform norm from the first $N$
Chebyshev coefficients of its derivative of order $q$. The coefficient errors
are bounded in the Euclidean norm. Additional measurements are linear combinations
of the leading boundary moments, each with its own tolerance.
For each fixed $q$, we obtain two-sided bounds for the minimax error
in terms of linear programs in $\lfloor(q-1)/2\rfloor$ variables.
We construct a linear recovery method that attains the optimal order.
For exact data, we determine the best possible error rate after each
additional measurement down to the residual order $N^{1/2-q}$.
In particular, for $q=4$, replacing the last of $N$ exact coefficients by the first boundary moment reduces the minimax error from order $N^{-3/2}$ to order $N^{-7/2}$.
The lower bound allows adaptive choices of arbitrary continuous linear functionals.

We obtain analogous bounds for sensors whose readings depend on moments
at both endpoints. For a cantilever beam, measuring the bending moment at the root,
the tip deflection or the tip rotation improves the order of recovery
if both the coefficient error bound and the sensor tolerance
are $o(N^{-3/2})$. Even an exact measurement of the shear force
at the root leaves the order unchanged.
For one additional arbitrary continuous linear functional of the coefficients, for example a sensor at an interior point, we obtain two-sided bounds for every error level $\delta\in[0,1]$ of the known coefficients. The effective tolerance of the reading is determined by the residual of a weighted least-squares fit of the functional by the boundary moments. It includes an irreducible contribution from the tail of the series.
For several interior sensors, we obtain two-sided bounds when the errors in the known coefficients are small.
Under a smoothness condition on the series tail, measurements of the load
at Chebyshev--Gauss nodes yield the coefficient model.
\end{abstract}

\section{Problem formulation}

In spectral methods for ordinary differential equations, the unknowns are often the Chebyshev coefficients of the highest derivative. Repeated integration then gives the solution \cite{cl1957,gr1991}. Separate boundary rows of the linear system determine the constants of integration \cite[\S~1, item~4]{ot2013}. A cantilever beam of constant flexural rigidity provides an example. The deflection is obtained by integrating the distributed load four times from the clamped end and imposing the boundary conditions \cite[p.~3]{pe2020}. In wing tests, strain-gauge bridges calibrated for shear force and bending moment measure the loads at the root \cite{sah1954}. String potentiometers and digital image correlation measure wingtip deflection, and an inclinometer measures rotation at the root \cite[pp.~13--15]{pe2020}. Deflection can also be recovered by integrating measured strains from the clamped end. If a support at the other end imposes zero deflection there, this value can be used to correct the accumulated error \cite[pp.~17--19]{krt2007}. We use the beam to study which sensor to add when the first Chebyshev coefficients of the load are known up to an error. Corollary~\ref{cor:beam} answers this question.

Integration from a fixed endpoint introduces low-frequency terms into each high-frequency Chebyshev mode. Their coefficients decay at different rates. A single additional measurement can therefore change the order of the recovery error. We address two questions. How can one compare sensors that measure different linear combinations of these coefficients with different accuracies? How many arbitrary linear measurements are needed in addition to the known part of the spectrum?

Consider two sets of $N$ exact scalar observations for $q=4$. The minimax error from the first $N$ coefficients is of order $N^{-3/2}$. With the first $N-1$ coefficients and the first boundary moment $M_1(f)=L(f^{(3)})$ in \eqref{eq:mom}, the error is of order $(N-1)^{-7/2}$ by Theorem~\ref{thm:count}. Thus, for the same number of observations, the improvement factor is of order $N^2$. This comparison counts observations. Their individual costs may differ.

Consider the following orthonormal system for the weight $(1-x^2)^{-1/2}$ on $[-1,1]$.
\[
 p_0=\pi^{-1/2},\qquad p_k=cT_k,\quad c=\sqrt{2/\pi}\quad(k\ge1),\qquad
 T_k(\cos\theta)=\cos(k\theta).
\]
Let $q\ge1$ be a fixed integer. For $a$ in the unit ball of the real space $\ell_2$, set
\[
 Jg(x)=\int_{-1}^{x}g(t)\,dt,\qquad
 f=Sa=\sum_{k=0}^{\infty}a_k J^q p_k .
\]
Thus $a_k$ are the coefficients of $f^{(q)}$. We assume that the initial values $f^{(d)}(-1)$, $0\le d<q$, are known and that the corresponding Taylor polynomial has been subtracted. We seek to recover $f$ in $C[-1,1]$ from the observations $y_k=a_k+\xi_k$, $0\le k<N$, where $\|\xi\|_2\le\delta\le1$. We call the first $N$ coefficients the \emph{prefix}; $y$ is its noisy observation.

Define the mean $Lg=\pi^{-1}\int_{-1}^{1}g(x)(1-x^2)^{-1/2}\,dx$, the polynomials $\phi_d(x)=(1+x)^d/d!$, and the zero-mean antiderivative $Ag=Jg-L(Jg)$. The functions $f$ and $A^{q}f^{(q)}$ have the same $q$th derivative, so their difference is a polynomial of degree less than $q$. Expanding this polynomial in powers of $1+x$ gives
\begin{equation}\label{eq:decomp}
 f=A^{q}f^{(q)}+\sum_{j=1}^{q}M_j(f)\,\phi_{q-j}.
\end{equation}
Since $f^{(q-j)}(-1)=0$ and $(A^{q}f^{(q)})^{(q-j)}=A^{j}f^{(q)}$, we obtain $M_j(f)=-(A^{j}f^{(q)})(-1)$. Set $m=\lfloor(q-1)/2\rfloor$, $P_j=\phi_{q-j}$ for $1\le j\le q$, and $Pu=\sum_{j=1}^m u_{j}P_j$. We use the term boundary moments for all coefficients of the full polynomial correction. We refer to $M_1,\dots,M_m$ as the leading boundary moments. We include the terms in \eqref{eq:decomp} with $j>m$ in the remainder (Section~\ref{sec:spectral}). The leading moments can be expressed in terms of the means of the derivatives. In \eqref{eq:decomp}, we apply the map $g\mapsto L(g^{(q-j)})$ to both sides. Using $L(A^{i}g)=0$ for $i\ge1$ and $L\phi_0=1$, we obtain
\begin{equation}\label{eq:mom}
 L(f^{(q-j)})=M_j(f)+\sum_{i=1}^{j-1}(L\phi_{j-i})M_i(f),
 \qquad 1\le j\le m .
\end{equation}
The contribution to the coordinate $M_j$ from the $k$th mode is of order $k^{-2j}$ (Lemma~\ref{lem:spectral-estimates}), whereas each mean $L(f^{(q-j)})$ with $j\ge2$ also contains the term $(L\phi_{j-1})M_1$ of order $k^{-2}$.
For the vector of leading boundary moments write $M=M(f)=(M_1(f),\dots,M_m(f))$. The additional data have the form $z=GM+\eta$, where $G$ is a known real matrix of size $b\times m$, $|\eta_i|\le\varepsilon_i$, and all combinations of errors are allowed. A zero tolerance corresponds to an exact measurement. We remove any unused row from the matrix and allow the set of rows to be empty. For a given matrix, define the minimax error by
\[
 R(G,\varepsilon)=\inf_\Phi\
 \sup_{\|a\|_2\le1,\ \|\xi\|_2\le\delta,\ |\eta_i|\le\varepsilon_i}
 \|Sa-\Phi(y,z)\|_\infty .
\]
The infimum is over all deterministic maps into $C[-1,1]$. We suppress the dependence of $R$ on $N,\delta,q$. The notation $\asymp_q$ denotes two-sided bounds with positive constants depending only on $q$, valid for $N\ge N_0(q)$.

\paragraph{Closest previous results.}
Sharapudinov, Magomed-Kasumov and Magomedov constructed the Sobolev orthonormal system $\{T_{q,k}\}$ in \cite[p.~9, formulas (3.1)--(3.6)]{sh2015}. In our normalization, $J^q p_k=c\,T_{q,q+k}$ for $k\ge0$, including the constant mode. Thus $f=Sa$ is their mixed series with zero Taylor polynomial. For exact data the partial sum $f_N$ in Section~\ref{sec:spectral} coincides with $Y_{N+q-1}(f)$ in \cite[formula (1.7)]{sh2015}. These sums converge uniformly for each such function \cite[Corollary~2]{sh2015}. Theorem~\ref{thm:count} with $\ell=0$ and $q\ge3$ determines the limit of accuracy on the entire ball. No method using only the prefix can improve on the order $N^{-3/2}$.

Explicit formulas for the iterated antiderivatives of Chebyshev polynomials and the boundary corrections for $k\ge q+1$ appear in \cite[p.~11, formulas (3.14)--(3.17)]{sh2015}. A decomposition of the function also appears in \cite[\S~7]{sh2018}. These formulas yield upper bounds for the tails. For periodic problems with noisy Fourier coefficients, exact minimax errors were obtained in \cite[Theorems 2--3]{mo2002}. Optimal orders for differentiation and summation from noisy coefficients are known for Chebyshev series \cite[\S\S~4, 6]{ss2026} and for Laguerre series in the weighted uniform norm \cite{sv2026diff} and \cite{sv2026sum}. The theory of recovery from inaccurate linear information provides lower bounds based on inputs consistent with zero data \cite[Ch.~2]{pl1996} and optimal linear recovery maps for scalar functionals \cite[Theorem 4 of the authors' version]{ef2021}. In our problem we need to determine which values of several boundary moments can be realized by \emph{one} function consistent with the observations and how large the error can be on their common kernel. These two estimates yield the lower bound for an arbitrary matrix $G$.

\section{Main results}\label{sec:main}
\paragraph{Where the rates come from.}
By \eqref{eq:decomp}, $f$ is the sum of the zero-mean part $A^{q}f^{(q)}$ and a polynomial whose coefficients are the boundary moments. The operator $A$ keeps these two parts apart. For $k\ge2$,
\[
 AT_k=\frac{T_{k+1}}{2(k+1)}-\frac{T_{k-1}}{2(k-1)} ,
\]
so $A^{q}T_k$ contains only the modes $k-q,\dots,k+q$. For $k>2q$ it is orthogonal to all polynomials of degree less than $q$, and $\|A^{q}T_k\|_\infty\le(2/k)^q$ (Section~\ref{sec:spectral}). A high mode of $f^{(q)}$ thus stays a high mode of $A^{q}f^{(q)}$, and the low-frequency content produced by the modes $k>2q$ of $f^{(q)}$ is collected in the boundary polynomial.

The $k$th mode contributes $b_{jk}=M_j(J^{q}p_k)$ to the moment $M_j$. By Lemma~\ref{lem:spectral-estimates},
\[
 b_{jk}=-c\,\frac{(-1)^k(2j-1)!!}{\prod_{v=1}^j(k^2-v^2)}\sim-c\,(-1)^k(2j-1)!!\,k^{-2j}\qquad(k\to\infty).
\]
At the endpoint each integration gains two powers of $k$, not one. In the recurrence for $\mu_i(k)=(A^{i}T_k)(-1)$ in the proof of Lemma~\ref{lem:spectral-estimates}, the two terms $\mu_i(k+1)/(2(k+1))$ and $\mu_i(k-1)/(2(k-1))$ have the same sign, so their difference nearly cancels. One factor $k^{-1}$ comes from the integration and one from this cancellation. At an interior point $\cos\theta$ the neighbouring modes differ in phase by $2\theta$, and the oscillatory contribution has amplitude of order $k^{-j}$ (Section~\ref{sec:interior}).

The unknown tail $(a_k)_{k\ge N}$ is only bounded in $\ell_2$. By the Cauchy--Schwarz inequality it changes $M_j$ by at most $(\sum_{k\ge N}b_{jk}^2)^{1/2}$, which is of order $N^{1/2-2j}$. It changes the remainder after subtraction of the first $m$ boundary moments by at most a quantity of order $N^{1/2-q}$ (Lemma~\ref{lem:spectral-estimates}). The prefix error $\xi$ adds a term of order $\delta$ to both. A moment with $2j\ge q$ is therefore determined by the prefix as accurately as the remainder itself. Only the $m=\lfloor(q-1)/2\rfloor$ moments with $2j<q$ need separate measurements.

\begin{center}
\small
\begin{tabular}{rccl}
\hline
$q$ & $m$ & orders $N^{1/2-2j}$, $1\le j\le m$ & remainder $N^{1/2-q}$\\
\hline
1, 2 & 0 & --- & $N^{-1/2}$, $N^{-3/2}$\\
3, 4 & 1 & $N^{-3/2}$ & $N^{-5/2}$, $N^{-7/2}$\\
5, 6 & 2 & $N^{-3/2}$, $N^{-7/2}$ & $N^{-9/2}$, $N^{-11/2}$\\
7, 8 & 3 & $N^{-3/2}$, $N^{-7/2}$, $N^{-11/2}$ & $N^{-13/2}$, $N^{-15/2}$\\
\hline
\end{tabular}
\end{center}

To describe the uncertainty in $M\in\mathbb R^m$, consider inputs consistent with zero data. The observed prefix then confines the moment vector to a box $|u_j|\lesssim s_j$, and each additional reading cuts out a slab $|(Gu)_i|\le\varepsilon_i$. The error is of the order of $r$ plus the radius $h$ of the intersection in the maximum norm. The upper bound is attained by correcting the partial sum with linear combinations of the measurement residuals (Section~\ref{sec:mixed}). The lower bound uses three inputs for which zero data are admissible. The first is an oscillatory tail in the block $[N,2N)$ with vanishing leading moments; it gives the order $N^{1/2-q}$. The second is hidden in the noisy prefix and gives the order $\delta$. The third combines prefix and tail to realize a fixed positive multiple of a maximizing point of the intersection and gives the order $h$.

\paragraph{Notation.}
For $1\le j\le m$ define
\[
 w_j=N^{1/2-2j},\qquad s_j=w_j+\delta,\qquad r=N^{1/2-q}+\delta .
\]
The first two quantities describe the uncertainty in the moment given exact and noisy prefix data, respectively, and $r$ is the order of the error when all leading moments are measured exactly. Set
\begin{equation}\label{eq:h}
 h=\max\{\|u\|_\infty:\ |u_j|\le s_j,\quad |(Gu)_i|\le\varepsilon_i\}.
\end{equation}
If $m=0$, we set $h=0$ and take all empty sums below to be zero.

\begin{theorem}\label{thm:mixed}
For any fixed system of mixed measurements and $N\ge N_0(q)$, we have
\[
 R(G,\varepsilon)\asymp_q r+h .
\]
The constants are uniform over all matrices $G$, numbers of rows, and admissible error bounds. The linear recovery method \eqref{eq:mixed-method} of Section~\ref{sec:mixed} attains the upper bound up to a constant factor. Its weights can be computed by solving $m$ linear programs before the data are collected. In particular, for direct observations of the leading moments with individual tolerances,
\begin{equation}\label{eq:direct}
 R(I,\varepsilon)\asymp_q
 N^{1/2-q}+\delta+\sum_{j=1}^{m}\min\{\varepsilon_j,N^{1/2-2j}\}.
\end{equation}
In this formula, a missing reading can be represented by setting $\varepsilon_j=+\infty$.
\end{theorem}

In the second problem, the prefix is known exactly. We then allow up to $\ell$ arbitrary exact continuous linear measurements of the \emph{entire sequence} $a$. If the measurements are chosen sequentially, each functional may depend on the prefix and all previous readings. Let $e_\ell(N)$ denote the infimum of the worst-case error over all such choices of measurements and recovery algorithms.
\begin{theorem}\label{thm:count}
For $0\le\ell\le m$ and $N\ge N_0(q)$, we have
\[
 e_\ell(N)\asymp_q
 \begin{cases}
 N^{1/2-2(\ell+1)},&0\le\ell<m,\\
 N^{1/2-q},&\ell=m .
 \end{cases}
\]
Measuring the first $\ell$ moments in \eqref{eq:mom} attains the upper bound up to a constant factor. To achieve the order $N^{1/2-q}$, it is necessary and sufficient to take $m$ additional exact measurements.
\end{theorem}
Theorem~\ref{thm:count} covers arbitrary exact linear information. Theorem~\ref{thm:mixed} allows different tolerances for the prescribed moment measurements. For $q=1,2$ we have $m=0$, so the spectral prefix alone suffices to attain the order of the remainder. Sensors at the right endpoint of the interval and sensors at the root of a cantilever beam also measure moments at the right endpoint. An analogue of Theorem~\ref{thm:mixed} for these sensors is proved in Section~\ref{ssec:ends} (Theorem~\ref{thm:ends} and Corollary~\ref{cor:beam}). For sensors at interior points and for an arbitrary additional linear functional, see Propositions~\ref{prop:interior} and~\ref{prop:functional}. The latter gives a two-sided bound for one functional and every $\delta\in[0,1]$.

\subsection{Example: sixfold integration}\label{ssec:six}

Let $q=6$. Since $L(1+x)=1$, the two moments in \eqref{eq:mom} take the form
\[
 M_1=L(f^{(5)}),\qquad M_2=L(f^{(4)}-f^{(5)}).
\]
With an exact prefix, the optimal orders of the error with no additional readings, with one exact measurement, and with two exact measurements are $N^{-3/2}$, $N^{-7/2}$, and $N^{-11/2}$, respectively. For two direct sensors we obtain
\[
 R(I,\varepsilon)\asymp N^{-11/2}+\delta
       +\min(\varepsilon_1,N^{-3/2})+\min(\varepsilon_2,N^{-7/2}).
\]
Here the tolerances apply to $M_1$ and $M_2$ measured directly. If the sensors measure $L(f^{(5)})$ and $L(f^{(4)})$, their rows in the same coordinates are $(1,0)$ and $(1,1)$. This allows us to account for the original tolerances before subtracting the readings.

Now consider two sensors with the same tolerance $\varepsilon$ and rows $(1,0)$, $(1,t)$. Let $t\ne0$. The inequalities $|u_1|\le\varepsilon$ and $|u_1+t u_2|\le\varepsilon$ imply $|u_2|\le2\varepsilon/|t|$. Conversely, the feasible set contains segments on the two coordinate axes with half-lengths $\min(s_1,\varepsilon)$ and $\min(s_2,\varepsilon/|t|)$, respectively. By Theorem~\ref{thm:mixed},
\[
 R\asymp r+\min(s_1,\varepsilon)+\min(s_2,\varepsilon/|t|),
\]
with constants uniform in $t$. For $t=0$, the second sensor leaves an uncertainty of $s_2$ even when $\varepsilon=0$.

In particular, if $\delta=0$, $t=N^{-3}$, and $\varepsilon=N^{-6}$, the rows are linearly independent, yet the order of the minimax error for this pair is $N^{-7/2}$. Replacing the second sensor with a direct measurement of $M_2$ at the same tolerance improves the order to $N^{-11/2}$. Thus the finite-dimensional optimization problem for sensor selection accounts for both the measurement directions and the tolerance of each sensor.
Section~\ref{ssec:num-six} compares these sets of sensors numerically.

\subsection{Further related work}
For weighted Wiener classes, Solodky and Volynets \cite[Theorem~5.8]{sv2026herrec} determined, up to constant factors, the minimum number of noisy Fourier--Hermite coefficients needed to attain the minimax rate in the uniform norm. Theorem~\ref{thm:count} determines how many additional linear measurements are needed to attain the residual order $N^{1/2-q}$ when all data are exact and the first $N$ Chebyshev coefficients are given.

A related problem for the Poisson equation, in which finitely many linear measurements of the solution replace unknown boundary data, is studied in \cite[\S\S~1.1--1.2]{bbcddp2024}. There the boundary data belong to a ball in $H^s(\Gamma)$, and the error is measured in $H^1(\Omega)$.

Boundary moments play the role of the endpoint corrections in the Krylov--Lanczos acceleration of Fourier series of nonperiodic functions. There, polynomials that carry the jumps of the function and of its first derivatives are subtracted. In Eckhoff's version these jumps are computed from the coefficients themselves. For the history and a recent analysis for Dirac eigenfunction expansions, in which the boundary values are found from a block Vandermonde system, see \cite[\S~1]{bgp2026}. In our class the coefficient vector is only bounded in $\ell_2$ and has no asymptotic expansion. Therefore the first $N$ coefficients do not determine the boundary moments of the tail. This is why separate measurements are needed and why the lower bounds below hold.

For the Poisson equation with unknown boundary data, recovery from point values of the solution at interior points is studied in \cite{bds2025}. The error estimates there deteriorate as the points approach the boundary, and the authors note that the stated powers of the distance need not be sharp \cite[\S~6]{bds2025}. Proposition~\ref{prop:interior} treats the one-dimensional analogue for fixed interior sensors.

For a linear functional, Gaussian noise $\mathcal N(0,\sigma^2 I)$ in the data and deterministic noise bounded by $\delta=\sigma$ in $\ell_2$ lead to optimal affine algorithms whose errors agree up to absolute factors \cite[Theorem~4.5]{pl1996}, \cite{do1994}. Truncation methods with Chebyshev polynomials have been extended to partial derivatives of bivariate functions on hyperbolic crosses \cite{ks2026}, and the Legendre truncation method for differentiation is analysed in \cite{ky2025}. For exact data, sampling widths in the uniform norm on reproducing kernel Hilbert spaces with bounded kernel are compared with Gelfand widths in \cite{npu2026}.

\section{Boundary moments and the remainder}\label{sec:spectral}

Write $b_{jk}=M_j(J^q p_k)$ for $1\le j\le q$, $E_k=J^q p_k-\sum_{j=1}^m b_{jk}P_j$, $\rho=N^{1/2-q}$, and
\[
  E=f-PM(f),\qquad
  \widehat E(y)=\sum_{k=0}^{N-1}y_k E_k,\qquad
  \widehat M_j(y)=\sum_{k=0}^{N-1}y_k b_{jk}.
\]
Thus $E$ is the remainder after subtraction of the leading part of the boundary polynomial. For the partial sum $f_N=\sum_{k=0}^{N-1}y_{k}J^{q}p_k$ formed from the observations, we have $\widehat M(y)=M(f_N)$ and $\widehat E(y)=f_N-P\widehat M(y)$.
The positive constants $c_q,C_q$ depend only on $q$ and may
vary from one estimate to the next.

\begin{lemma}\label{lem:spectral-estimates}
For $k>2q$, the coefficients $b_{jk}$ with $1\le j\le m$
and the remainder $E_k$ satisfy
\begin{equation}
\label{eq:chebint-bjk}
  b_{jk}=-c\,\frac{(-1)^k(2j-1)!!}
                       {\prod_{v=1}^j(k^2-v^2)},\qquad
  \|E_k\|_\infty\le C_q k^{-q}.
\end{equation}
For all admissible inputs and data,
\begin{equation}
\label{eq:chebint-prefix-errors}
  \|E-\widehat E(y)\|_\infty\le C_q r,\qquad
  |M_j(f)-\widehat M_j(y)|\le C_q s_j\quad (1\le j\le m).
\end{equation}
\end{lemma}

\begin{proof}
The modal decomposition and the boundary correction formula for the full
function are given in \cite{sh2015,sh2018}
(formulas (3.14), (3.16), (3.17) and (7.13)--(7.18), respectively).
We derive the formulas we need in our normalization.

The map $a\mapsto f^{(q)}=\sum_{k}a_{k}p_k$ is an isometry from $\ell_2$
into $L_2$ with the Chebyshev weight. The operator $J$ is continuous from this
space into $C[-1,1]$ since $\int_{-1}^{1}|g|\le\sqrt{\pi/2}\,\|g\|$,
where $\|g\|$ is the norm in this space. Hence $A$,
$S$, and the functionals $M_j$ are also continuous. It follows that $M_j(f)=\sum_k a_{k}b_{jk}$ and
$E=\sum_k a_{k}E_k$, with uniform convergence of the series for $E$.

For $k\ge2$ we have
\[
  AT_k=\frac{T_{k+1}}{2(k+1)}-\frac{T_{k-1}}{2(k-1)},
\]
since the right-hand side has derivative $T_k$ (as follows from
$T_k(\cos\theta)=\cos k\theta$) and mean zero. Applying $A^i$ to
this identity and evaluating at $-1$, we find that
$\mu_i(k)=(A^{i}T_k)(-1)$ satisfies the recurrence
\[
  \mu_{i+1}(k)=\frac{\mu_i(k+1)}{2(k+1)}-\frac{\mu_i(k-1)}{2(k-1)},
  \qquad \mu_0(k)=(-1)^k .
\]
We prove by induction on $i$ that for $k>i$,
\begin{equation}\label{eq:mu}
  \mu_i(k)=\frac{(-1)^k(2i-1)!!\,k}{(k-i)(k-i+1)\cdots(k+i)}
        =\frac{(-1)^k(2i-1)!!}{\prod_{v=1}^{i}(k^2-v^2)},\qquad (-1)!!=1 .
\end{equation}
The identity is immediate for $i=0$. For the step from $i$ to $i+1$ with $k>i+1$,
substitute the first fraction in \eqref{eq:mu} into the recurrence. After cancelling
$k\pm1$ and taking the common denominator $(k-i-1)\cdots(k+i+1)$, we obtain the numerator
\[
  \frac{(-1)^k(2i-1)!!}{2}\bigl((k+i)(k+i+1)-(k-i-1)(k-i)\bigr)
  =(-1)^k(2i+1)!!\,k .
\]
This proves \eqref{eq:mu} for $i+1$. Since $b_{jk}=-c\,\mu_j(k)$ for $k\ge1$,
the formula for $b_{jk}$ in \eqref{eq:chebint-bjk} holds for all $k>j$.

We now estimate the remainder after subtracting the contributions of the first $m$ moments.
For $k>d$, in $d$ applications of $A$ to $T_k$, the mode indices change by one at each step
and remain in $[k-d,k+d]$. By the formula for $AT_k$, at each step the sum of the absolute values of the coefficients
is at most the previous sum divided by $k-d$.
Hence $\|A^{d}T_k\|_\infty\le(k-d)^{-d}$. By \eqref{eq:decomp}, for $k\ge1$,
\[
  E_k=c\,A^{q}T_k+\sum_{j=m+1}^{q}b_{jk}P_j .
\]
For $k>2q$ we have $\|A^{q}T_k\|_\infty\le(2/k)^q$ and
$|b_{jk}|\le c\,(2j-1)!!\,(4/3)^{j}k^{-2j}$. Moreover, $2j\ge2(m+1)\ge q$
for $j>m$. This gives the bound on $E_k$ in \eqref{eq:chebint-bjk}.
In particular,
\[
  \left(\sum_{k\ge N}\|E_k\|_\infty^2\right)^{1/2}
       \le C_q N^{1/2-q},\qquad
  \left(\sum_{k\ge N}|b_{jk}|^2\right)^{1/2}\le C_q w_j .
\]
The corresponding sums over all $k\ge 0$ are bounded by constants $C_q$ since there are only finitely many terms with
$k\le2q$. Since
$E-\widehat E(y)=\sum_{k\ge N}a_{k}E_k-\sum_{k<N}\xi_{k}E_k$ and
$M_j(f)-\widehat M_j(y)=\sum_{k\ge N}a_{k}b_{jk}-\sum_{k<N}\xi_{k}b_{jk}$,
the Cauchy--Schwarz inequality yields \eqref{eq:chebint-prefix-errors}.
\end{proof}

All lower bounds in this paper rest on one observation, stated precisely in Section~\ref{sec:mixed}. If all data of an input $a$ can be zero, then $a$ and $-a$ cannot be distinguished, and no method has worst-case error below $\|Sa\|_\infty$. The lemmas below construct such inputs. Lemma~\ref{lem:low-part} bounds
$\|Sa\|_\infty$ from below in terms of the moments and a functional $U$ that
detects a remainder of order $\rho$. The functional $U$ vanishes on polynomials of degree less than $q$, so it does not see the boundary polynomial. Lemma~\ref{lem:witnesses} constructs inputs
with prescribed leading moments and an input with vanishing leading moments and a large value of $U$. On indices of one parity, the coefficients of $U$ alternate in sign at every step, whereas a linear combination of the moment rows can change sign only a bounded number of times. This discrepancy gives the required input.

\begin{lemma}\label{lem:low-part}
Let $\Pi$ be the orthogonal projection with respect to the Chebyshev weight onto polynomials
of degree less than $q$, obtained by truncating the Chebyshev series, and set
$U(g)=g(0)-(\Pi g)(0)$. If $a_k=0$ for $k\le 2q$, then
\begin{equation}\label{eq:low-part}
  \|Sa\|_\infty\ge\kappa_q\max\bigl\{\|M(Sa)\|_\infty,\ |U(Sa)|\bigr\},
  \qquad
  U(Sa)=c\sum_k a_k\,(A^{q}T_k)(0),
\end{equation}
for some constant $\kappa_q>0$. For $k>2q$, the quantity $(A^{q}T_k)(0)$ vanishes
if $k+q$ is odd, and for even $k+q$ we have
\begin{equation}\label{eq:Aq-zero}
  (A^{q}T_k)(0)=(-1)^{(k+q)/2}\nu_k,\qquad
  (k+q)^{-q}\le\nu_k\le(k-q)^{-q},
\end{equation}
with $\nu_{k+2}<\nu_k$. For odd $k+q$ we set $\nu_k=0$, so that $|(A^{q}T_k)(0)|=\nu_k$ for all $k>2q$.
\end{lemma}

\begin{proof}
By \eqref{eq:decomp}, $Sa=A^{q}f^{(q)}+\sum_{j=1}^{q}M_j(Sa)P_j$, where
$f^{(q)}=c\sum_{k>2q}a_{k}T_k$. By the continuity of $A$ (see the proof of
Lemma~\ref{lem:spectral-estimates}), $A^{q}f^{(q)}=c\sum_k a_{k}A^{q}T_k$ with
uniform convergence. All modes of $A^{q}T_k$ for $k>2q$ have indices at
least $k-q>q$, so $A^{q}f^{(q)}$ is orthogonal to polynomials of degree
less than $q$. Hence $\Pi Sa=\sum_{j=1}^{q}M_j(Sa)P_j$ and
$U(Sa)=(A^{q}f^{(q)})(0)$, which gives the second identity in \eqref{eq:low-part}.
Each Chebyshev coefficient of $g$ has absolute value at most
$2\|g\|_\infty$, so $\|\Pi g\|_\infty\le 2q\|g\|_\infty$ and
$|U(g)|\le(1+2q)\|g\|_\infty$. The polynomials $P_1,\dots,P_q$ are linearly
independent, so $\|\Pi Sa\|_\infty\ge c_q\max_{j\le q}|M_j(Sa)|$.
This proves \eqref{eq:low-part}.

Expand $A^{q}T_k$ over the $2^q$ sequences of steps $n\mapsto n\pm1$.
A step to $n+1$ contributes a factor $1/(2(n+1))$, and a step to $n-1$ contributes a factor
$-1/(2(n-1))$. All indices lie in $[k-q,k+q]$, and $k-q\ge2$.
A sequence with $d$ downward steps ends at $T_{k+q-2d}$, and
$T_{k+q-2d}(0)=(-1)^d\cos((k+q)\pi/2)$. This equals zero for odd $k+q$ and
$(-1)^{d+(k+q)/2}$ in the even case. The factor $(-1)^d$ cancels the sign
of the coefficient of the sequence. Thus $\nu_k$ is a sum of $2^q$
products, each with $q$ factors of the form $1/(2n)$, where $n\in[k-q,k+q]$. This
gives the bounds in \eqref{eq:Aq-zero}. Each product decreases when
$k$ is replaced by $k+2$.
\end{proof}

\begin{lemma}\label{lem:witnesses}
Let $B=\{k:\ N\le k<2N\}$. For $1\le j\le m$, let $\psi_j$ denote
the sequence with entries $w_j^{-1}b_{jk}$ for $k\in B$ and zeros outside
$B$. For $a$ supported in $B$, we have $M_j(Sa)=w_j\langle a,\psi_j\rangle$
and, for $N>2q$, by \eqref{eq:Aq-zero} and the Cauchy--Schwarz inequality,
\begin{equation}\label{eq:U-upper}
  |U(Sa)|\le c\,\|a\|_2\Bigl(\sum_{k\in B}\nu_k^2\Bigr)^{1/2}\le \Theta_q\rho\,\|a\|_2 .
\end{equation}
For $N\ge N_0(q)$, the following assertions hold.
\begin{enumerate}
\item[(a)] The Gram matrix $\Gamma=(\langle\psi_i,\psi_j\rangle)_{i,j=1}^m$
satisfies $\Gamma\ge\gamma_q I$ for some $\gamma_q>0$.
\item[(b)] For each $u\in\mathbb R^m$ there exists an $a$ in the linear
span of $\psi_1,\dots,\psi_m$ such that $M(Sa)=u$ and
$\|a\|_2\le C_q\max_j|u_j|/w_j$.
\item[(c)] If $0\le\ell<m$ and $a$ belongs to the linear span of
$\psi_1,\dots,\psi_{\ell+1}$, then
$\max_{j\le\ell+1}|M_j(Sa)|\ge\sigma_{q}w_{\ell+1}\|a\|_2$, where
$\sigma_q=(\gamma_q/m)^{1/2}$.
\item[(d)] There exists a unit vector $z$ supported in $B$ and orthogonal to
all $\psi_j$, that is, with $M(Sz)=0$, such that $|U(Sz)|\ge\theta_q\rho$
for some $\theta_q>0$.
\item[(e)] For each $u\in\mathbb R^m$ there exists an $a$ supported in
$\{2q+1,\dots,2q+m\}$ such that $M(Sa)=u$ and $\|a\|_2\le C_q\|u\|_\infty$.
\end{enumerate}
\end{lemma}

\begin{proof}
(a) Let $t_k=k/N$. By \eqref{eq:chebint-bjk}, uniformly for $k\in B$,
\[
  w_j^{-1}b_{jk}=-c(-1)^k(2j-1)!!\,N^{-1/2}t_k^{-2j}\bigl(1+O_q(N^{-2})\bigr).
\]
Thus $\langle\psi_i,\psi_j\rangle$ is a Riemann sum with mesh size $1/N$,
and it converges to the inner product of $c(2i-1)!!\,t^{-2i}$ and
$c(2j-1)!!\,t^{-2j}$ in $L_2[1,2]$. The limiting Gram matrix is positive
definite because a linear combination of these functions is a polynomial in $t^{-2}$
and vanishes on $[1,2]$ only if all its coefficients vanish. Thus for
large $N$ the smallest eigenvalue of $\Gamma$ is at least half
the smallest eigenvalue of the limiting matrix.

(b), (c) Prescribe the first $d$ moments on the linear span of
$\psi_1,\dots,\psi_d$, where $1\le d\le m$. For $a=\sum_{j=1}^d\lambda_j\psi_j$,
the conditions $M_j(Sa)=u_j$ are equivalent to the system $\Gamma_d\lambda=\zeta$,
where $\Gamma_d$ is the principal submatrix of $\Gamma$ corresponding to the first $d$ indices and
$\zeta_j=u_j/w_j$. By (a), $\Gamma_d\ge\gamma_q I$. Hence the solution is unique and
\[
  \|a\|_2^2=\zeta^{\mathsf T}\Gamma_d^{-1}\zeta
  \le\frac{d}{\gamma_q}\max_{j\le d}\frac{|u_j|^2}{w_j^2}.
\]
Taking $d=m$ gives (b). For $d=\ell+1$, we substitute $u_j=M_j(Sa)$
and use $w_j\ge w_{\ell+1}$ for $j\le\ell+1$ to obtain (c).

(d) We impose $q+1$ conditions, so that the same vector will also work at both endpoints in Section~\ref{ssec:ends}.
On $I=\{k\in B:k+q\text{ is even}\}$ set
\[
 d_k=(A^{q}T_k)(0),\qquad
 \beta_i(k)=\frac{(2i-1)!!}{\prod_{v=1}^i(k^2-v^2)},\quad 1\le i\le q+1,
 \qquad E=\operatorname{span}\{\beta_1,\ldots,\beta_{q+1}\}\subset\mathbb R^I .
\]
By \eqref{eq:Aq-zero}, $d_k$ alternates in sign on $I$ and $|d_k|\ge(3N)^{-q}$ for $N>2q$.
Pair consecutive indices of $I$ disjointly, leaving at most one unpaired.
For any $g\in E$, multiplying $g_k$ by the positive common denominator $\prod_{v=1}^{q+1}(k^2-v^2)$ gives a polynomial in $k^2$ of degree at most $q$.
Thus $g$ has strictly opposite signs on at most $q$ pairs, since each such pair requires a distinct root and the zero polynomial has no such pairs.
On every remaining pair at least one error $|d_k-g_k|$ is at least $(3N)^{-q}$.
For $N\ge8(q+1)$ there are at least $N/8$ remaining pairs, so $\operatorname{dist}_2(d,E)\ge c_q\rho$.

Normalize the orthogonal projection of $d$ onto $E^\perp$ and extend it by zero to obtain $z$.
On $I$ the factor $(-1)^k$ is constant, so \eqref{eq:chebint-bjk} gives $M(Sz)=0$.
By \eqref{eq:low-part}, $U(Sz)=c\langle d,z\rangle=c\operatorname{dist}_2(d,E)\ge c_q\rho$.

(e) It suffices to verify that the matrix $(b_{jk})$, $1\le j\le m$,
$2q<k\le 2q+m$, is nonsingular. Suppose that $\sum_j\lambda_{j}b_{jk}=0$ for these $k$.
Multiplying by $-(-1)^k\prod_{v=1}^m(k^2-v^2)/c$ gives $R(k^2)=0$ for
the polynomial
\[
  R(x)=\sum_{j=1}^m\lambda_j(2j-1)!!\prod_{v=j+1}^{m}(x-v^2)
\]
of degree less than $m$. It has $m$ distinct roots $k^2$, so $R\equiv0$.
The polynomials multiplying the $\lambda_j$ have distinct degrees, so all $\lambda_j=0$.
The norm of the inverse matrix depends only on $q$.
\end{proof}

\section{Mixed measurements, recovery method and sensor selection}\label{sec:mixed}

\paragraph{Reducing lower bounds to zero data.}
Consider the measurements that a deterministic algorithm selects when
the observed prefix and all subsequent readings are zero. This \emph{zero-data
branch} determines the functionals, their tolerances, and the number of measurements.
Let $\mathcal N(a)$ denote the set of possible data for input $a$
under this choice. If $0\in\mathcal N(a)$, then $0\in\mathcal N(-a)$
by linearity of the measurements and symmetry of the errors. For both inputs the algorithm
follows the same branch and returns the same function $g$. Since
$\max\{\|Sa-g\|_\infty,\|Sa+g\|_\infty\}\ge\|Sa\|_\infty$,
the worst-case error of this algorithm is at least
\begin{equation}
 \sup\{\|Sa\|_\infty:\ \|a\|_2\le1,\ 0\in\mathcal N(a)\}.
 \label{eq:zero-data}
\end{equation}
For a fixed set of sensors this is the standard bound
\cite[Theorems~2.1, 2.2 and Lemma~2.2, pp.~18--21]{pl1996}.

\begin{proof}[Proof of Theorem~\ref{thm:mixed}]
Let $\mathcal I$ denote the row index set of $G$. Each measured
quantity is represented by a row of $G$ in the coordinates $M$.
The method corrects the estimate $\widehat M(y)$ of the leading moments by linear combinations of the measurement residuals $z-G\widehat M(y)$. For the $j$th coordinate and any vector of weights $\lambda$, we show below that the error is at most a constant depending only on $q$ times the objective in \eqref{eq:mixed-dual}. Linear programming duality shows that the best $\lambda$ gives $h_j$.

\paragraph{Dual program and recovery method.}
For $m>0$, let $h_j$ be the maximum of $u_j$ subject to
$|u_k|\le s_k$ and $|(Gu)_i|\le\varepsilon_i$.
By symmetry, $h=\max_j h_j$. If $e_j$ denotes the $j$th coordinate
vector, linear programming duality gives
(cf.~\cite[Theorem~4]{ef2021})
\begin{equation}
 h_j=\min_{\lambda\in\mathbb R^{|\mathcal I|}}
     \left\{
       \sum_{k=1}^{m} s_k\bigl|(e_j-G^{\mathsf T}\lambda)_k\bigr|
       +\sum_{i\in\mathcal I}\varepsilon_i|\lambda_i|
     \right\}.
 \label{eq:mixed-dual}
\end{equation}
The differences between the nonnegative multipliers for the pairs of inequalities
$|u_k|\le s_k$ and $|(Gu)_i|\le\varepsilon_i$ are
$(e_j-G^{\mathsf T}\lambda)_k$ and $\lambda_i$, respectively. The minimum sum of two
such multipliers with a given difference is its absolute value. The primal problem is feasible
and bounded, so the minimum is attained and equals $h_j$, even
when the tolerances are zero.

Let $D$ be the matrix whose $j$th row is
$\lambda^{(j)\mathsf T}$ for a minimizer $\lambda^{(j)}$
in \eqref{eq:mixed-dual}. The recovery method corrects the partial sum
using the measurement residuals to give
\begin{equation}
 \widehat f(y,z)=f_N+PD\bigl(z-G\widehat M(y)\bigr),\qquad
 f_N=\sum_{k=0}^{N-1}y_{k}J^{q}p_k .
 \label{eq:mixed-method}
\end{equation}
With no readings or when $m=0$, the method reduces to the partial sum.
To estimate the error, let $v=M(Sa)-\widehat M(y)$.
By the definition of $E$ and the identity $z-G\widehat M(y)=Gv+\eta$, we have
\[
 Sa-\widehat f=E-\widehat E(y)+P\bigl(v-D(Gv+\eta)\bigr).
\]
Let $K_q$ be a common constant in \eqref{eq:chebint-prefix-errors}.
Then $|v_k|\le K_q s_k$. For the $j$th row of $D$, set $\lambda=\lambda^{(j)}$.
We use \eqref{eq:mixed-dual} to bound the error in this coordinate.
\[
 \bigl|v_j-\lambda^{\mathsf T}(Gv+\eta)\bigr|
 \le K_q\sum_{k=1}^m s_k\bigl|(e_j-G^{\mathsf T}\lambda)_k\bigr|
     +\sum_{i\in\mathcal I}\varepsilon_i|\lambda_i|
 \le\max\{1,K_q\}h_j .
\]
Since $\|\phi_d\|_\infty=2^d/d!$, we have $\|Pu\|_\infty\le e^2\|u\|_\infty$.
Together with the estimate $\|E-\widehat E(y)\|_\infty\le K_q r$, this gives the upper
bound $K_q r+e^2\max\{1,K_q\}h$ for the error of \eqref{eq:mixed-method}.

\paragraph{Lower bound.}
We construct three inputs for which zero data are admissible and apply
\eqref{eq:zero-data}. Suppose that $N>3q+1$, so that the indices
$2q+1,\dots,2q+m+1$ lie in the prefix, and that $N\ge N_0(q)$ as in
Lemma~\ref{lem:witnesses}. All three inputs satisfy $a_k=0$ for $k\le 2q$,
so \eqref{eq:low-part} applies to each of them.

The input $z$ from Lemma~\ref{lem:witnesses}(d) has zero prefix and vanishing leading boundary moments. Hence $R\ge\|Sz\|_\infty\ge\kappa_q|U(Sz)|\ge
\kappa_q\theta_q\rho$.

There exists a unit vector $v_*$ supported on
$\{2q+1,\dots,2q+m+1\}$ with $M(Sv_*)=0$, since this system has $m$ equations in $m+1$
unknowns. The function $Sv_*=J^q\bigl(\sum_k v_{*k}p_k\bigr)$ is nonzero
because $J^q$ is injective and the $p_k$ are linearly independent. We choose $v_*$ to depend
only on $q$. The input $\delta v_*$ is supported in the prefix and has norm
$\delta$ and vanishing leading moments, so $R\ge\delta\|Sv_*\|_\infty=c_q\delta$.

Let $u$ attain $h$ in \eqref{eq:h}. Set $u'_j=u_{j}w_j/s_j$ and
$u''_j=u_j\delta/s_j$, so that $u=u'+u''$, $|u'_j|\le w_j$, and
$|u''_j|\le\delta$. By Lemma~\ref{lem:witnesses}(b), (e), there exist $a'$
supported on $B$ and $a''$ supported on $\{2q+1,\dots,2q+m\}$ such
that $M(Sa')=u'$, $M(Sa'')=u''$, $\|a'\|_2\le C_q$, and
$\|a''\|_2\le C_q\delta$, where $C_q\ge1$. The input $a=(a'+a'')/(2C_q)$
has norm at most $1$ and its prefix $a''/(2C_q)$ has norm at most
$\delta$. Its moments $M(Sa)=u/(2C_q)$ satisfy
$|(GM(Sa))_i|\le\varepsilon_i$. Thus zero data are admissible for this
input, and \eqref{eq:low-part} gives $R\ge\kappa_q\|u\|_\infty/(2C_q)=c_{q}h$.

The three bounds yield $R\ge c_q\max\{\rho,\delta,h\}\ge c_q(r+h)/3$. When
$m=0$, the third input is unnecessary.

\paragraph{Direct measurements of moments.}
Suppose that each row of $G$ is a coordinate vector and thus measures a single moment $M_j$. Let
$\varepsilon_j$ be the smallest tolerance among the measurements of $M_j$
($\varepsilon_j=+\infty$ if there are none). Then the set in \eqref{eq:h}
is a box and $h=\max_j\min(s_j,\varepsilon_j)$. For
fixed $m$ the maximum is comparable to the sum. Moreover,
$\min(w_j,\varepsilon_j)\le\min(s_j,\varepsilon_j)\le\min(w_j,\varepsilon_j)+\delta$
and $\delta\le r$. This proves \eqref{eq:direct}.

The weights can be written down explicitly. In \eqref{eq:mixed-dual}, at $\lambda=0$
the objective equals $s_j$, and at the unit vector corresponding to
the measurement of $M_j$ with the smallest tolerance it equals $\varepsilon_j$.
The smaller of these two values is $h_j$. Thus if $\varepsilon_j<s_j$,
we use this reading. Otherwise we retain the estimate based on the prefix.
The latter case includes the possibility that $M_j$ is unmeasured.
\end{proof}

\paragraph{Computational cost.}
For a fixed set of sensors, the weights $D$ can be computed before the data
arrive by solving $m$ linear programs. Each primal program
has $m$ variables and $2(m+|\mathcal I|)$ inequalities accounting for both signs,
independently of the prefix length $N$.
The correction $PD(z-G\widehat M(y))$ requires $O(m(1+|\mathcal I|))$
operations in addition to the cost of computing $f_N$ and $\widehat M(y)$.
For fixed $q$ and precomputed modal coefficients,
computing $\widehat M(y)$ and evaluating $f_N$ at a single point
takes $O_q(N)$ operations.

\paragraph{Selection from a finite list.}
Suppose each sensor $i$ has a nonnegative cost $c_i$
and can be used once.
Given a budget $\mathcal C\ge0$, we compute $h(\mathcal I)$ for all sets satisfying
$\sum_{i\in\mathcal I}c_i\le \mathcal C$ and select a minimizer.
Exhaustive search may require examining exponentially many sets.
By Theorem~\ref{thm:mixed}, the order of the minimax error is
$r+\min_{\mathcal I}h(\mathcal I)$ over this family.
To guarantee an error of at most $\tau$, one can choose the least expensive set
for which $K_{q}r+e^2\max\{1,K_q\}h(\mathcal I)\le\tau$
provided the constants are known and at least one set satisfies this inequality.

The same order holds for deterministic sequential
sensor selection with a worst-case budget of $\mathcal C$.
The set $\mathcal I_0$ selected by the algorithm on the zero-data
branch (zero observed prefix and zero readings) meets the budget. Hence the error
of the adaptive algorithm is at least the quantity in
\eqref{eq:zero-data} for $\mathcal I_0$. By the proof of the
lower bound, this quantity is at least $c_q(r+h(\mathcal I_0))$,
while a fixed set minimizing $h$ gives an upper bound
of the same order.

\section{Arbitrary exact measurements}\label{sec:count}

We now prove Theorem~\ref{thm:count}. Measure $M_1,\dots,M_\ell$ exactly.
For $\delta=0$, method \eqref{eq:mixed-method} takes the form
\[
 \widehat f=f_N+\sum_{j=1}^{\ell}\bigl(M_j(f)-\widehat M_j(y)\bigr)P_j ,
 \qquad y_k=a_k\ (k<N).
\]
By \eqref{eq:direct} and the rule for choosing the weights for direct measurements, its error
is at most $C_q(\rho+\sum_{j=\ell+1}^{m}w_j)$. For $\ell<m$, the largest
term is $w_{\ell+1}$, and for $\ell=m$ only $\rho$ remains.

For the lower bound, let $V_\ell$ be the linear span of
$\psi_1,\dots,\psi_{\ell+1}$ if $\ell<m$ and the span of $\psi_1,\dots,\psi_m,z$
if $\ell=m$ (Lemma~\ref{lem:witnesses}). By (a) and (d), $\dim V_\ell=\ell+1$,
and every vector in $V_\ell$ has zero prefix. Consider any selection rule.
On the zero-data branch it selects at most $\ell$ functionals, so
$V_\ell$ contains a unit vector $a$ in their common kernel. For this vector, zero
data are admissible, and by \eqref{eq:zero-data} the error of any algorithm using this rule is at least
$\|Sa\|_\infty$. For $\ell<m$, Lemma~\ref{lem:witnesses}(c) and
\eqref{eq:low-part} give $\|Sa\|_\infty\ge\kappa_q\sigma_{q}w_{\ell+1}$.

Now let $\ell=m$. Write $a=x+\beta z$, where $x$ lies in the span of
$\psi_1,\dots,\psi_m$. The leading moments depend only on $x$,
since $M(Sz)=0$. For $m>0$, Lemma~\ref{lem:witnesses}(c)
with $\ell=m-1$, the inequality $\rho\le w_m$, and \eqref{eq:low-part} give
\[
 \rho\|x\|_2\le\sigma_q^{-1}\|M(Sa)\|_\infty\le C_q\|Sa\|_\infty .
\]
For $m=0$, the last bound on $\rho\|x\|_2$ holds because $x=0$.
It remains to bound the coefficient of $z$. By Lemma~\ref{lem:witnesses}(d),
\eqref{eq:U-upper}, and \eqref{eq:low-part},
\[
 \theta_q\rho|\beta|\le |U(Sa)|+|U(Sx)|
 \le \kappa_q^{-1}\|Sa\|_\infty+\Theta_q\rho\|x\|_2\le C_q\|Sa\|_\infty .
\]
Since $1=\|a\|_2\le\|x\|_2+|\beta|$, we obtain $\|Sa\|_\infty\ge c_q\rho$.

Here we estimate the Gelfand numbers of the operator $S$ restricted to the kernel of the exact prefix map. For the unit ball of a Hilbert space, the equality of the optimal error under exact linear information and the corresponding Gelfand number follows from the general theory \cite[Propositions 9--10 and \S~6.2.2 of the authors' version]{knu2025}. The sequence of scales $w_1,\ldots,w_m,\rho$ is specific to this operator.

\section{Boundary moments at both endpoints and the cantilever beam}\label{ssec:ends}

A sensor at the right endpoint responds both to the moments $M_j$ and to the values of $A^{j}f^{(q)}$ at $1$. Set $n=q+1$ and, for $1\le i\le n$, define
\[
 M_i(f)=-(A^{i}f^{(q)})(-1),\qquad M_i^{+}(f)=(A^{i}f^{(q)})(1).
\]
For $i\le q$ the first definition agrees with that in \S~1.
We call both families, including the additional moment at each endpoint, boundary moments and collect them in the vector
\[
 \mathcal M(f)=(M_1,\dots,M_n,M_1^{+},\dots,M_n^{+})(f)\in\mathbb R^{2n}.
\]
Define $w_i,s_i$ by the same formulas as before for all $i\le n$. For $j\le q$, differentiate \eqref{eq:decomp} a total of $q-j$ times, and for $j=q+1$, integrate it. This gives
\begin{equation}\label{eq:deriv}
 f^{(q-j)}=A^{j}f^{(q)}+\sum_{i=1}^{j}M_i(f)\,\phi_{j-i},\qquad 1\le j\le n,
\end{equation}
where for $j=q+1$ we set $f^{(-1)}=Jf$. In this case \eqref{eq:deriv} follows by integrating \eqref{eq:decomp}. Indeed, $J(A^{q}f^{(q)})$ and $A^{q+1}f^{(q)}+M_{q+1}(f)\phi_0$ have the same derivative and both vanish at $-1$, and $J\phi_{q-i}=\phi_{q+1-i}$. At $x=1$ we obtain
\begin{equation}\label{eq:far-end}
 f^{(q-j)}(1)=M_j^{+}(f)+\sum_{i=1}^{j}\frac{2^{j-i}}{(j-i)!}\,M_i(f),\qquad 1\le j\le n .
\end{equation}
Since $f^{(d)}(-1)=0$ for $d<q$, we have $\int_{-1}^{1}f^{(d)}=f^{(d-1)}(1)$ for $1\le d\le q$ and $\int_{-1}^{1}f=(Jf)(1)$. Thus the values $f^{(d)}(1)$, $0\le d<q$, and the integrals $\int_{-1}^{1}f^{(d)}$, $0\le d\le q$, are exact linear combinations of the coordinates of $\mathcal M(f)$.

We obtain the modal coefficients of the moments at the right endpoint by the reflection $(\mathcal R g)(x)=g(-x)$. The functions $A\mathcal R g$ and $-\mathcal R Ag$ have the same derivative $\mathcal R g$ and both have zero mean because the weight is even. Hence $A\mathcal R=-\mathcal R A$. The identity $\mathcal R T_k=(-1)^{k}T_k$ implies
\[
 (A^{i}T_k)(1)=(-1)^{i+k}(A^{i}T_k)(-1)=(-1)^{i+k}\mu_i(k),
\]
and by \eqref{eq:mu}, for $k>i$ we have
\begin{equation}\label{eq:b-plus}
 b_{ik}=-c(-1)^{k}\beta_i(k),\qquad
 b^{+}_{ik}=M_i^{+}(J^{q}p_k)=c(-1)^{i}\beta_i(k),\qquad
 \beta_i(k)=\frac{(2i-1)!!}{\prod_{v=1}^{i}(k^2-v^2)} .
\end{equation}
The formula for $b_{ik}=M_i(J^{q}p_k)=-c\mu_i(k)$ when $i=q+1$ follows directly from the definition.

Let $V$ be a linear map from $\mathbb R^{2n}$ into the space of polynomials of degree less than $q$. We seek to recover
\[
 S_{V}a=A^{q}(Sa)^{(q)}+V\mathcal M(Sa)
\]
from the observed prefix $y$ and the readings $z=G\mathcal M(Sa)+\eta$, where $G$ is a real matrix of size $b\times 2n$ and $|\eta_\iota|\le\varepsilon_\iota$. Define the minimax error $R_V(G,\varepsilon)$ in the same way as $R(G,\varepsilon)$ with $S_{V}a$ in place of $Sa$. For $V_{0}u=\sum_{j=1}^{q}u_{j}\phi_{q-j}$, identity \eqref{eq:decomp} gives $S_{V_0}=S$. A cantilever beam corresponds to a different choice of $V$ (Corollary~\ref{cor:beam}). We write vectors $u\in\mathbb R^{2n}$ as $(u_1,\dots,u_n,u_1^{+},\dots,u_n^{+})$ and set
\begin{equation}\label{eq:hV}
 h_V=\max\bigl\{\|Vu\|_\infty:\ |u_i|\le s_i,\ |u_i^{+}|\le s_{i}\ (1\le i\le n),\ |(Gu)_\iota|\le\varepsilon_\iota\bigr\}.
\end{equation}

\begin{theorem}\label{thm:ends}
For $N\ge N_0(q)$ we have
\[
 R_V(G,\varepsilon)\asymp_q r+h_V ,
\]
with constants independent of $V$, $G$, the number of rows, and the tolerances. The linear method \eqref{eq:ends-method} attains this order. Its weights can be computed before the data arrive by solving at most $q$ linear programs.
\end{theorem}

\begin{lemma}\label{lem:ends-witnesses}
Let $B$ be the block from Lemma~\ref{lem:witnesses}. For $N\ge N_0(q)$ the following statements hold.
\begin{enumerate}
\item[(a)] For every $u\in\mathbb R^{2n}$ there exists a sequence $a$ supported on $B$ such that $\mathcal M(Sa)=u$ and $\|a\|_{2}\le C_{q}\max_{i}\max\{|u_i|,|u_i^{+}|\}/w_i$.
\item[(b)] For every $u\in\mathbb R^{2n}$ there exists a sequence $a$ supported on $\{2q+1,\dots,2q+2n\}$ such that $\mathcal M(Sa)=u$ and $\|a\|_{2}\le C_{q}\|u\|_\infty$.
\item[(c)] There exists a unit vector $z$ supported on $B$ such that $\mathcal M(Sz)=0$ and $|U(Sz)|\ge\theta'_{q}\rho$ for some $\theta'_q>0$.
\end{enumerate}
\end{lemma}

\begin{proof}
Suppose that $a_k=0$ for $k\le n$. Set $\Sigma^{0}_i(a)=c\sum_{k\ \text{even}}a_{k}\beta_i(k)$ and $\Sigma^{1}_i(a)=c\sum_{k\ \text{odd}}a_{k}\beta_i(k)$. By \eqref{eq:b-plus} we have
\[
 M_i(Sa)=\Sigma^{1}_i(a)-\Sigma^{0}_i(a),\qquad M_i^{+}(Sa)=(-1)^{i}\bigl(\Sigma^{0}_i(a)+\Sigma^{1}_i(a)\bigr).
\]
Thus $\mathcal M(Sa)=u$ if and only if
\[
 \Sigma^{0}_i(a)=\tfrac12\bigl((-1)^{i}u_i^{+}-u_{i}\bigr),\qquad \Sigma^{1}_i(a)=\tfrac12\bigl((-1)^{i}u_i^{+}+u_{i}\bigr),\qquad 1\le i\le n,
\]
and the absolute values of the right-hand sides are at most $\max\{|u_i|,|u_i^{+}|\}$. The vector $\Sigma^{0}$ depends only on the even-indexed coordinates of $a$, whereas $\Sigma^{1}$ depends only on the odd-indexed ones. We can therefore prescribe the two vectors independently.

(a) For $\varsigma\in\{0,1\}$, let $\psi^{\varsigma}_i$, $1\le i\le n$, be the sequence with entries $w_i^{-1}c\beta_i(k)$ for $k\in B$, $k\equiv\varsigma\pmod 2$, and zero elsewhere. Then $\Sigma^{\varsigma}_i(a)=w_{i}\langle a,\psi^{\varsigma}_{i}\rangle$ for $a$ supported on $B$. As in the proof of Lemma~\ref{lem:witnesses}(a), the Gram matrix of $\psi^{\varsigma}_1,\dots,\psi^{\varsigma}_n$ is half a Riemann sum with mesh $2/N$. It converges to half the positive definite Gram matrix of the functions $c(2i-1)!!\,t^{-2i}$, $i\le n$, in $L_2[1,2]$. Thus for large $N$ it is bounded below by $\gamma'_{q}I$ for some $\gamma'_q>0$. The construction in Lemma~\ref{lem:witnesses}(b) yields $a^{\varsigma}$ in the span of $\psi^{\varsigma}_1,\dots,\psi^{\varsigma}_n$ with the prescribed values of $\Sigma^{\varsigma}_i(a^{\varsigma})$ and with $\|a^{\varsigma}\|_2^{2}\le n\max_{i}\bigl(\Sigma^{\varsigma}_i/w_{i}\bigr)^2/\gamma'_q$. The vector $a=a^{0}+a^{1}$ has the required properties.

(b) The indices $2q+1,\dots,2q+2n$ include exactly $n$ even and $n$ odd indices, all greater than $n$. For each parity the matrix $(\beta_i(k))$, $1\le i\le n$, is nonsingular. The proof of Lemma~\ref{lem:witnesses}(e) applies verbatim with $m$ replaced by $n$, since $\prod_{v=1}^{n}(k^2-v^2)\beta_i(k)=(2i-1)!!\prod_{v=i+1}^{n}(k^2-v^2)$. The inverse matrices depend only on $q$.

(c) The vector $z$ constructed in Lemma~\ref{lem:witnesses}(d) is supported on indices of one parity and annihilates all the rows $\beta_i$, $1\le i\le q+1$. By \eqref{eq:b-plus}, both moment rows for each $i$ are constant multiples of $\beta_i$ on this support. Thus $\mathcal M(Sz)=0$, and the bound for $|U(Sz)|$ is unchanged.
\end{proof}

\begin{proof}[Proof of Theorem~\ref{thm:ends}]
\emph{Method.} Write $Vu=\sum_{l=0}^{q-1}(Hu)_{l}\phi_l$ with a real matrix $H$ of size $q\times2n$. The coefficient $(Hu)_l$ equals $(Vu)^{(l)}(-1)$. Let $h^{(l)}$ be the maximum of $(Hu)_l$ over the set in \eqref{eq:hV}. The same duality argument as in \eqref{eq:mixed-dual} gives
\[
 h^{(l)}=\min_{\lambda\in\mathbb R^{b}}\Bigl\{\sum_{i=1}^{n}s_{i}\bigl(|(H_l-\lambda^{\mathsf T}G)_i|+|(H_l-\lambda^{\mathsf T}G)_i^{+}|\bigr)+\sum_{\iota}\varepsilon_\iota|\lambda_\iota|\Bigr\},
\]
where $H_l$ is the $l$th row of $H$ and the superscript $^{+}$ indicates the coordinate corresponding to $u_i^{+}$. Let $D$ be the matrix of size $q\times b$ whose $l$th row is the transposed minimizer $\lambda^{(l)\mathsf T}$, and set $\Phi v=\sum_{l=0}^{q-1}v_{l}\phi_l$. Define $g_N=\sum_{k<N}y_{k}p_k$ and $\widehat{\mathcal M}(y)=\mathcal M(J^{q}g_N)$. Evaluating the model on the partial sum of the load expansion and correcting for the measurement residuals gives the recovery method
\begin{equation}\label{eq:ends-method}
 \widehat F(y,z)=F_N+\Phi D\bigl(z-G\widehat{\mathcal M}(y)\bigr),\qquad
 F_N=A^{q}g_N+V\widehat{\mathcal M}(y).
\end{equation}
Here $G\widehat{\mathcal M}(y)$ gives the predicted readings of the same sensors for the model $F_N$. For $V=V_0$ we have $F_N=f_N$.

\emph{Upper bound.} By \eqref{eq:b-plus}, $|b^{+}_{ik}|=|b_{ik}|$ for $k>i$. Thus the proof of Lemma~\ref{lem:spectral-estimates} gives, for $v=\mathcal M(Sa)-\widehat{\mathcal M}(y)$, the bounds $|v_i|,|v_i^{+}|\le K'_{q}s_i$, $1\le i\le n$. The estimate $\|A^{q}T_{k}\|_\infty\le(2/k)^q$ for $k>2q$ and the Cauchy--Schwarz inequality imply $\|A^{q}((Sa)^{(q)}-g_N)\|_\infty\le K'_{q}r$. Since $z=G\mathcal M(Sa)+\eta$,
\[
 S_{V}a-\widehat F=A^{q}\bigl((Sa)^{(q)}-g_{N}\bigr)+\Phi\bigl((H-DG)v-D\eta\bigr).
\]
As in the proof of Theorem~\ref{thm:mixed}, the $l$th coordinate of $(H-DG)v-D\eta$ has absolute value at most $\max\{1,K'_{q}\}h^{(l)}$. By Markov's inequality, $|(Hu)_l|\le\|(Vu)^{(l)}\|_\infty\le(q-1)^{2l}\|Vu\|_\infty$, so $h^{(l)}\le(q-1)^{2l}h_V$. Using $\|\phi_{l}\|_\infty=2^l/l!$, we obtain
\[
 \|S_{V}a-\widehat F\|_\infty\le K'_{q}r+\max\{1,K'_{q}\}\sum_{l=0}^{q-1}\frac{2^l(q-1)^{2l}}{l!}\,h_{V}\le C_q(r+h_V).
\]

\emph{Lower bound.} The reduction \eqref{eq:zero-data} holds with $S_{V}a$ in place of $Sa$ since it uses only linearity. Suppose that $a_k=0$ for $k\le2q$. As in the proof of Lemma~\ref{lem:low-part}, the function $A^{q}(Sa)^{(q)}$ is orthogonal to all polynomials of degree less than $q$. Hence $\Pi S_{V}a=V\mathcal M(Sa)$ and $U(S_{V}a)=U(Sa)$, and
\[
 \|S_{V}a\|_\infty\ge\max\Bigl\{\frac{\|V\mathcal M(Sa)\|_\infty}{2q},\ \frac{|U(Sa)|}{1+2q}\Bigr\}.
\]
Suppose that $N>4q+3$, so that the indices $2q+1,\dots,2q+2n+1$ lie in the prefix. We construct three inputs for which zero data are admissible. The input $z$ from Lemma~\ref{lem:ends-witnesses}(c) has zero prefix and zero exact sensor values, so $R_{V}\ge|U(Sz)|/(1+2q)\ge c_{q}\rho$. There exists a unit vector $v_*$ supported on $\{2q+1,\dots,2q+2n+1\}$ with $\mathcal M(Sv_*)=0$, since this system has $2n$ equations in $2n+1$ unknowns. We can choose $v_*$ to depend only on $q$. The operator $A$ is injective because $(Ag)'=g$. Hence $S_{V}v_*=A^{q}\sum_{k}v_{*k}p_{k}\ne0$, and the input $\delta v_*$ gives $R_{V}\ge c_{q}\delta$. Finally, let $u$ attain $h_V$ in \eqref{eq:hV}. Write $u=u'+u''$, multiplying each coordinate with index $i$ by $w_i/s_i$ and $\delta/s_i$, respectively. By Lemma~\ref{lem:ends-witnesses}(a), (b), there exist $a'$ supported on $B$ and $a''$ supported on $\{2q+1,\dots,2q+2n\}$ such that $\mathcal M(Sa')=u'$, $\mathcal M(Sa'')=u''$, $\|a'\|_{2}\le C_q$, and $\|a''\|_{2}\le C_{q}\delta$, where $C_{q}\ge1$. The input $a=(a'+a'')/(2C_q)$ has norm at most $1$. Its prefix has norm at most $\delta$, and its exact sensor values $Gu/(2C_q)$ lie within the tolerances. Hence $R_{V}\ge\|Vu\|_\infty/(4qC_q)=c_{q}h_V$. The three bounds yield $R_{V}\ge c_q(r+h_V)/3$.
\end{proof}

The two-sided bound in Theorem~\ref{thm:mixed} (and hence \eqref{eq:direct}) follows from Theorem~\ref{thm:ends} up to constant factors. Suppose that $V=V_0$ and that the rows of $G$ depend only on $u_1,\dots,u_m$. The coefficient of $\phi_{q-j}$ in $V_{0}u$ is $u_j$, so Markov's inequality gives $h\le(q-1)^{2(q-1)}h_{V_0}$. Conversely, on the set in \eqref{eq:hV} we have $|u_j|\le h$ for $j\le m$ and $|u_j|\le s_{j}\le r$ for $j>m$, so $h_{V_0}\le e^2(h+r)$. Even an exact measurement at the right endpoint may yield no improvement. For example, by \eqref{eq:far-end} we have
\[
 f^{(q-1)}(1)=\int_{-1}^{1}f^{(q)}=M_1+M_1^{+};
\]
the vector with $u_1=-u_1^{+}=s_1$ and all other coordinates zero annihilates this row, so $h_{V_0}\ge\|\phi_{q-1}\|_\infty s_1$. If there are no other sensors, then for $q\ge3$ the error remains of order $N^{-3/2}+\delta$, as in the absence of sensors.

\begin{corollary}\label{cor:beam}
Let $q=4$ and let the load be $g=\sum_{k}a_{k}p_k$, with $\|a\|_{2}\le1$. Suppose the deflection $w$ satisfies
\[
 w^{(4)}=g,\qquad w(-1)=w'(-1)=0,\qquad w^{\prime\prime}(1)=w^{\prime\prime\prime}(1)=0
\]
with the clamped end at $-1$ and the free end at $1$. We recover $w$ in $C[-1,1]$ from the observed prefix $y$ and any subset of four sensor readings. The available measurements are $w^{\prime\prime}(-1)$ (a bridge measuring the bending moment at the clamped end) with tolerance $\varepsilon_M$, $w^{\prime\prime\prime}(-1)$ (a bridge measuring the shear force) with tolerance $\varepsilon_Q$, the tip deflection $w(1)$ with tolerance $\varepsilon_w$, and the tip rotation $w'(1)$ with tolerance $\varepsilon_{w'}$. An omitted reading has tolerance $+\infty$. Then for $N\ge N_0$ we have
\[
 R\asymp N^{-7/2}+\delta+\min\{N^{-3/2},\varepsilon_M,\varepsilon_w,\varepsilon_{w'}\}
\]
with constants independent of all tolerances, including $\varepsilon_Q$. Even an exact shear force measurement leaves the order of the minimax error unchanged.
\end{corollary}

\begin{proof}
Set $f=J^{4}g=Sa$. Then $w=f+w^{\prime\prime}(-1)\phi_2+w^{\prime\prime\prime}(-1)\phi_3$, and the free end conditions give $w^{\prime\prime\prime}(-1)=-f^{\prime\prime\prime}(1)$ and $w^{\prime\prime}(-1)=-f^{\prime\prime}(1)-2w^{\prime\prime\prime}(-1)$. By \eqref{eq:far-end} with $j=1,2$ we have
\[
 w^{\prime\prime\prime}(-1)=-M_1-M_1^{+},\qquad w^{\prime\prime}(-1)=2M_1^{+}-M_2-M_2^{+}.
\]
Substituting these values and using \eqref{eq:decomp}, we obtain $w=S_{V_b}a$, where
\[
 V_{b}u=(2\phi_2-\phi_3)u_1^{+}-\phi_{2}u_2^{+}+\phi_{1}u_3+\phi_{0}u_4 :
\]
the left endpoint moments $M_1,M_2$ cancel. Hence $w(1)=M_4^{+}+(V_{b}\mathcal M)(1)$ and $w'(1)=M_3^{+}+(V_{b}\mathcal M)'(1)$, that is,
\[
 w(1)=\tfrac83M_1^{+}-2M_2^{+}+2M_3+M_4+M_4^{+},\qquad
 w'(1)=2M_1^{+}-2M_2^{+}+M_3+M_3^{+}.
\]
Each of the four sensors corresponds to a row of $G$, so Theorem~\ref{thm:ends} applies with $V=V_b$. The coefficient of $\phi_3$ in $V_{b}u$ is $-u_1^{+}$, and all other coordinates entering $V_b$ are bounded in absolute value by $s_2=r$. Thus Markov's inequality gives $r+h_{V_b}\asymp r+H$, where $H$ is the maximum of $|u_1^{+}|$ over the set in \eqref{eq:hV}. The rows for bending moment, deflection, and rotation give
\[
 |u_1^{+}|\le\tfrac12(\varepsilon_M+2r),\qquad |u_1^{+}|\le\tfrac38(\varepsilon_w+6r),\qquad |u_1^{+}|\le\tfrac12(\varepsilon_{w'}+4r),
\]
whence $H\le\min\{s_1,\varepsilon_M,\varepsilon_w,\varepsilon_{w'}\}+3r$. Conversely, the vector with $u_1^{+}=-u_1=t$ and all other coordinates zero annihilates the shear force row, and the other three rows give $2t$, $\tfrac83t$, and $2t$, respectively. For $t=\tfrac38\min\{s_1,\varepsilon_M,\varepsilon_w,\varepsilon_{w'}\}$ this vector is feasible. Since $s_1=N^{-3/2}+\delta$ and $\delta\le r$, the claim follows.
\end{proof}

Among the moments in the polynomial part of the beam deflection, the uncertainty due to the unobserved coefficients decreases most slowly for $M_1^{+}$ at the free end. With our sign convention the shear force bridge reads $-(M_1+M_1^{+})$, the negative of the total load. It cannot separate $M_1^{+}$ from $M_1$. The reading from the bending moment bridge, the tip deflection, and the tip rotation all involve $M_1^{+}$ without $M_1$.

\begin{remark}\label{rem:scale}
For every $N\ge1$ and every fixed set of sensors, the minimax error equals the zero-data radius $R_0$, the supremum of $\|w\|_\infty$ over all loads consistent with zero data. Indeed, zero data cannot distinguish between the deflections $w$ and $-w$, giving the lower bound $R_0$. Now fix any admissible data. Half the difference of any two compatible loads is consistent with zero data because the observations are linear and both the ball and the error sets are convex and centrally symmetric. By linearity of the boundary value problem, the corresponding deflections differ by at most $2R_0$ at every point.

All deflections have a common Lipschitz bound. Indeed, $\|g\|_{L_1[-1,1]}\le\sqrt2$ by the Cauchy--Schwarz inequality. Integrating from the free end gives $\|w^{\prime\prime\prime}\|_\infty\le\sqrt2$ and $\|w^{\prime\prime}\|_\infty\le2\sqrt2$. Integrating from the clamped end then gives $\|w'\|_\infty\le4\sqrt2$. Since $w(-1)=0$, the pointwise supremum and infimum of the compatible deflections are finite and satisfy the same Lipschitz bound. Their average is continuous and has uniform distance at most $R_0$ from every compatible deflection. This proves the upper bound.

\end{remark}

\section{Interior sensors and an arbitrary additional functional}\label{sec:interior}
We now allow sensor functionals beyond linear combinations of boundary moments. Proposition~\ref{prop:interior} covers any finite number $p$ of sensors that measure derivatives at interior points. Each exact sensor value is split explicitly into a combination of the moments and an oscillatory term. The lower bounds then require a threshold $N_1$ and, for general $\delta$, a factor $\kappa$, both depending on the positions of the sensors. Proposition~\ref{prop:functional} covers one arbitrary continuous linear functional of the coefficients. There the split is chosen by weighted least squares, and the bound is two-sided for every $\delta\in[0,1]$, without $N_1$ and $\kappa$. For a single interior sensor, taking for $\lambda$ in Proposition~\ref{prop:functional}(a) the explicit row $\mathbf g_1$ of the sensor defined below gives the upper bound of Proposition~\ref{prop:interior}(a) up to a constant factor. Proposition~\ref{prop:interior} is still needed for several sensors, and it gives the effective tolerances explicitly.

\paragraph{Interior sensors.}
The target remains $S_V a$, while the additional measurements concern the antiderivative $Sa$ with zero initial values. Suppose that sensor $l$, $1\le l\le p$, measures $f^{(q-j_l)}(x_l)$ for the function $f=Sa$ with tolerance $\varepsilon'_l$, where $x_l=\cos\theta_l\in(-1,1)$, $0<\theta_l<\pi$, $1\le j_l\le q$, and the pairs $(x_l,j_l)$ are distinct. By \eqref{eq:deriv},
\[
 f^{(q-j_l)}(x_l)=\mathbf g_l^{\mathsf T}\mathcal M(f)+\tau_l(a),\qquad
 \tau_l(a)=\sum_k a_{k}\tau_{lk},\quad \tau_{lk}=(A^{j_l}p_k)(x_l),
\]
where $(\mathbf g_l)_i=\phi_{j_l-i}(x_l)$ for $i\le j_l$ and the remaining components
of $\mathbf g_l\in\mathbb R^{2n}$ vanish. The term $\tau_l$
cannot be expressed in terms of $\mathcal M(f)$. To see this, for $1\le j\le q$
consider the following expansion, uniform in $\theta\in[0,\pi]$,
\[
 (A^{j}T_k)(\cos\theta)=\Bigl(\frac{\sin\theta}{k}\Bigr)^{j}\cos\Bigl(k\theta+\frac{j\pi}{2}\Bigr)+O_q(k^{-j-1}).
\]
This follows by induction from the formula for $AT_k$. Indeed, in passing from
$j$ to $j+1$, replacing $(k\pm1)^{-j-1}$ by $k^{-j-1}$ incurs an error of $O_q(k^{-j-2})$,
and the difference of the cosines is $-2\sin\theta\,\sin(k\theta+j\pi/2)$.
Thus $\tau_{lk}$ contains the frequency $\theta_l\notin\{0,\pi\}$,
whereas \eqref{eq:b-plus} contains only the frequencies $0$ and $\pi$.
The independence of these rows also follows from Lemma~\ref{lem:interior-witnesses}(b).
The tail norms
\[
 t_l=\Bigl(\sum_{k\ge N}\tau_{lk}^2\Bigr)^{1/2}
\]
satisfy $t_l\asymp_q(\sin\theta_l)^{j_l}N^{1/2-j_l}$ for $N\ge N_1$ (Lemma~\ref{lem:interior-witnesses}(a)). When $j_l=q$, corresponding to the function value $f(x_l)$, the tail norm is at most $C_q\rho$, whereas for $j_l<q$ it is of strictly larger order than $\rho$. For $\eta\in[0,\infty)^p$, let $h_V(\eta)$ denote the quantity in \eqref{eq:hV} subject to the additional constraints $|\mathbf g_l^{\mathsf T}u|\le\eta_l$, $1\le l\le p$. Write $\varepsilon'+t+\delta$ for the vector with components $\varepsilon'_l+t_l+\delta$.

\begin{proposition}\label{prop:interior}
Add these $p$ readings to those of Theorem~\ref{thm:ends}.
\begin{enumerate}
\item[(a)] For $N\ge N_0(q)$,
\[
 R_V\le C_q\bigl(r+h_V(\varepsilon'+t+\delta)\bigr).
\]
Method \eqref{eq:ends-method} attains this bound when the reading of sensor $l$ is compared with the value of the same sensor on the partial sum $f_N=J^{q}g_N$ and the weights are computed for the tolerances $\varepsilon'_l+t_l+\delta$.
\item[(b)] If $\delta\le\min_{l}t_l$ and $N\ge N_1$, then
\[
 R_V\asymp_{q,p}r+h_V(\varepsilon'+t)
\]
with constants uniform in $V$, $G$, and the tolerances. The threshold $N_1$ depends on $q$, $p$, $\min_l\sin\theta_l$, and the distances between the points. For a single sensor, we have $N_1=\max\{N_0(q),\,C_q(\sin\theta_1)^{-2j_1-1}\}$ and the constants depend only on $q$.
\item[(c)] For arbitrary $\delta$ and $N\ge2N_1$,
\[
 c_{q,p}\bigl(r+\kappa\,h_V(\varepsilon'+t+\delta)\bigr)\le R_V\le C_q\bigl(r+h_V(\varepsilon'+t+\delta)\bigr),
\]
where $\kappa\in(0,1]$ is defined in \eqref{eq:kappa} and is bounded below by a positive constant depending on $q$, $p$, and the points $x_l$. For a single sensor, $\kappa\ge c_q(\sin\theta_1)^{2j_1^2+j_1-1/2}$.
\end{enumerate}
\end{proposition}

The threshold $N_1$ for one sensor is given in Lemma~\ref{lem:interior-witnesses}. The factor $\kappa=\min\{1,\kappa_N\}$ is defined in \eqref{eq:kappa}: $\kappa_N$ is the smallest singular value of the map $a\mapsto(\tau_l(a))_{l\le p}$ on the sequences supported in $(2q,N)$ with vanishing moments.

\begin{proof}[Proof of (a)]
Let $v=\mathcal M(Sa)-\widehat{\mathcal M}(y)$ and $\tau_l(y)=\sum_{k<N}y_k\tau_{lk}$. The difference between the reading of sensor $l$ and its value on $f_N$ is $\mathbf g_l^{\mathsf T}v+\tau_l(a)-\tau_l(y)$ plus the measurement error. We have $\tau_l(a)-\tau_l(y)=\sum_{k\ge N}a_k\tau_{lk}-\sum_{k<N}\xi_k\tau_{lk}$ and $\sum_k\tau_{lk}^2\le C_q$, where the latter estimate follows from $\|A^{j}T_k\|_\infty\le(k-j)^{-j}$ for $k>j$ and $\|A^{j}p_k\|_\infty\le C_q$ for $k\le j$. Thus the difference in the preceding identity has absolute value at most $t_l+C_q\delta$.
Augment $G$ with the rows $\mathbf g_l^{\mathsf T}$ and denote the resulting
matrix by $\widetilde G$. Let $\eta'_l$ be the measurement error of sensor $l$.
Collect the errors for all rows in a single vector
\[
 \widetilde\eta=\bigl(\eta,(\eta'_l+\tau_l(a)-\tau_l(y))_{l=1}^p\bigr).
\]
Compute the weights $D$ for $\widetilde G$ using the original tolerances for the original rows
and the tolerances $\bar\varepsilon_l=\varepsilon'_l+t_l+\delta$ for the added rows.
Then $|\widetilde\eta_{b+l}|\le K\bar\varepsilon_l$, where $K=\max\{1,C_q\}$.
As in the proof of Theorem~\ref{thm:ends}, for $d=0,\ldots,q-1$ we obtain
\[
 \bigl|((H-D\widetilde G)v-D\widetilde\eta)_d\bigr|
 \le \max\{1,K'_q,K\}\,h^{(d)}(\bar\varepsilon).
\]
It remains to apply the bound $h^{(d)}(\bar\varepsilon)\le(q-1)^{2d}h_V(\bar\varepsilon)$.
\end{proof}

The lower bounds in (b) and (c) are proved in Appendix~\ref{app:interior}. Omitting $\delta$ from the effective tolerance in (c) can give the wrong order for the minimax error (see the example at the end of Appendix~\ref{app:interior}). In the lower bound in (c), $\kappa$ multiplies the entire term $h_V(\varepsilon'+t+\delta)$. Numerically, $\kappa$ is small. For $N=128$ and $x_1=0$ it equals $6.9\cdot10^{-3}$ for $q=4$, $j_1=2$ and $2.0\cdot10^{-8}$ for $q=6$, $j_1=6$.

The factor $\kappa$ and the threshold $N_1$ come from the row $\mathbf g_l$, which keeps the whole value $\tau_l$ outside the polynomial part. The tail of $\tau_l$ may be close to the span of the tail rows of the moments. This happens for a sensor near an endpoint, where $\tau_l$ is close to a Taylor combination of the moments at that endpoint. Moving this part of $\tau_l$ into the row removes both quantities, for any single linear functional of the coefficients.

Write $b_k=\mathcal M(J^{q}p_k)\in\mathbb R^{2n}$, so that $\mathcal M(Sa)=\sum_{k} a_k b_k$. For $\lambda\in\mathbb R^{2n}$, $\eta\in[0,\infty]$ and $\sigma\in(0,\infty)^n$ define
\begin{equation}\label{eq:H}
 H_V(\lambda,\eta;\sigma)=\max\bigl\{\|Vu\|_\infty:\ |u_i|\le\sigma_i,\ |u_i^{+}|\le\sigma_i\ (1\le i\le n),\ |(Gu)_\iota|\le\varepsilon_\iota,\ |\lambda^{\mathsf T}u|\le\eta\bigr\}.
\end{equation}
Thus $h_V=H_V(0,0;s)$ in \eqref{eq:hV}, with $s=(s_i)$ and $w=(w_i)$.

\begin{proposition}\label{prop:functional}
Add to the readings of Theorem~\ref{thm:ends} one reading $z'=\psi(a)+\eta'$ with $|\eta'|\le\varepsilon'\in[0,\infty]$, where $\psi(a)=\sum_{k}\psi_k a_k$ and $(\psi_k)\in\ell_2$. For $\lambda\in\mathbb R^{2n}$ set
\[
 t_\lambda=\Bigl(\sum_{k\ge N}(\psi_k-\lambda^{\mathsf T}b_k)^2\Bigr)^{1/2},\qquad
 \pi_\lambda=\Bigl(\sum_{k<N}(\psi_k-\lambda^{\mathsf T}b_k)^2\Bigr)^{1/2},
\]
let $\lambda_\delta$ minimize $t_\lambda^2+\delta^2\pi_\lambda^2$, and let $T_\delta$ be the square root of the minimum. For $N\ge N_0(q)$ the following statements hold, with constants independent of $V$, $G$, the tolerances, $\delta$, $\psi$ and $\varepsilon'$.
\begin{enumerate}
\item[(a)] For every $\lambda\in\mathbb R^{2n}$,
\[
 R_V\le C_q\bigl(r+H_V(\lambda,\varepsilon'+t_\lambda+\delta\pi_\lambda;s)\bigr).
\]
\item[(b)] $R_V\asymp_q r+H_V(\lambda_\delta,\varepsilon'+T_\delta;s)$.
\end{enumerate}
\end{proposition}

For a sensor measuring $f^{(q-j)}(x_0)$ we have $\psi_k=(J^{j}p_k)(x_0)$ and $|\psi_k|\le C_q/k$. Part (b) therefore holds for every $x_0\in[-1,1]$ and every $\delta\in[0,1]$, without the threshold $N_1$ and without the factor $\kappa$ of Proposition~\ref{prop:interior}. The vector $\lambda_\delta$ is a weighted least-squares fit of $(\psi_k)$ by the moment vectors $b_k$: the tail enters with weight $1$, and the prefix enters with weight $\delta^2$ because its coefficients are known up to $\delta$. For $\delta=0$, by \eqref{eq:deriv}, $\lambda_0=\mathbf g+\lambda_\tau$, where $\lambda_\tau$ is the least-squares coefficient vector of the tail of $\tau$.

A natural choice in (a) for a sensor at $x_0=1-d$ is the Taylor re-centring $\lambda^{\mathrm{tay}}_{(i)}=\mathbf g+\sum_{v=0}^{i}\frac{(-d)^v}{v!}e^{+}_{j-v}$, $0\le i<j$, where $e^{+}_{v}$ is the coordinate vector of $u_v^{+}$. Here $\pi_{\lambda^{\mathrm{tay}}_{(i)}}\le C_q d^{i+1}$ uniformly in $N$ for $i\le j-2$, while $\pi_{\lambda^{\mathrm{tay}}_{(j-1)}}\le c\,d^{j}N^{1/2}/j!$. Section~\ref{ssec:num-ends} compares this choice with the zero-data radius numerically.

\section{Recovery from point measurements}\label{sec:sampling}
The prefix can be estimated from the values of $g=f^{(q)}=\sum_k a_{k}p_k$ at the Chebyshev--Gauss nodes. Let $Q$ be the number of nodes, $1\le N\le Q$, $x_i=\cos\theta_i$, $\theta_i=(2i-1)\pi/(2Q)$, and suppose that we observe $v_i=g(x_i)+e_i$, $1\le i\le Q$. Set
\[
 \tilde y_k=\frac{\pi}{Q}\sum_{i=1}^{Q}v_i\,p_k(x_i)=a_k+\alpha_k+\omega_k,\qquad
 \omega_k=\frac{\pi}{Q}\sum_{i=1}^{Q}e_i\,p_k(x_i),\qquad 0\le k<N ;
\]
here $\omega$ is the noise and $\alpha$ is the aliasing error.

\begin{lemma}\label{lem:sampling}
Suppose that $\sum_k|a_k|<\infty$. Then the following statements hold.
\begin{enumerate}
\item[(a)] $\|\omega\|_2\le\sqrt{\pi/Q}\,\|e\|_2$. In particular, $\|\omega\|_2\le\sqrt\pi\,\sigma$ if $|e_i|\le\sigma$, and the constant $\sqrt\pi$ is sharp for every $N$. If the $e_i$ are independent with $\mathsf Ee_i=0$ and $\mathsf Ee_i^2=\sigma^2$, then $\mathsf E\|\omega\|_2^2=\pi N\sigma^2/Q$.
\item[(b)] $\|\alpha\|_2\le2\sqrt\pi\,E_Q(g)$, where $E_Q(g)=\min_{\deg P\le Q}\|g-P\|_\infty$.
\item[(c)] $\alpha_0=\sqrt2\sum_{j\ge1}(-1)^{j}a_{2jQ}$ and $\alpha_k=\sum_{j\ge1}(-1)^j(a_{2jQ-k}+a_{2jQ+k})$ for $1\le k<N$. If $s>1/2$ and the series on the right converges, then
\[
 \|\alpha\|_2\le\Bigl(\frac{2s}{2s-1}\Bigr)^{1/2}Q^{-s}\Bigl(\sum_{n\ge Q}n^{2s}a_n^2\Bigr)^{1/2}.
\]
\end{enumerate}
Thus, if $\|a\|_2\le1$ and $|e_i|\le\sigma$, then
$\|\tilde y-a_{<N}\|_2\le\sqrt\pi\,\sigma+\|\alpha\|_2$.
To apply the model with inexact coefficients, it remains to bound
$\|\alpha\|_2$ uniformly over the class (Remark~\ref{rem:sampling}).
\end{lemma}

\begin{proof}
The quadrature rule $\frac{\pi}{Q}\sum_{i}h(x_i)=\int_{-1}^{1}h(x)(1-x^2)^{-1/2}\,dx$ is exact for $\deg h\le2Q-1$. Hence the vectors $\sqrt{\pi/Q}\,(p_k(x_i))_{i=1}^{Q}$, $0\le k<Q$, are orthonormal, and the $\omega_k$ are the inner products of the first $N$ of these vectors with $\sqrt{\pi/Q}\,e$. This gives (a). For $e_i\equiv\sigma$ we have $\omega=\sqrt\pi\,\sigma\,(1,0,\dots,0)$.

(b) Let $\deg P\le Q$ and $\varrho=g-P$. The quadrature rule is exact for $Pp_k$, so
\[
 \alpha_k=\frac{\pi}{Q}\sum_{i=1}^{Q}\varrho(x_i)p_k(x_i)-\langle\varrho,p_k\rangle .
\]
By (a) and Bessel's inequality, each of the two vectors has norm at most $\sqrt\pi\,\|\varrho\|_\infty$.

(c) Since $2jQ\theta_i=j(2i-1)\pi$, we have $T_{2jQ\pm k}(x_i)=(-1)^{j}T_k(x_i)$, $T_{(2j+1)Q}(x_i)=0$, and $p_{2jQ}(x_i)=(-1)^j\sqrt2\,p_0(x_i)$. Substituting the series $g(x_i)=\sum_{n}a_{n}p_n(x_i)$ and using discrete orthogonality, we obtain the expressions for $\alpha_k$. This is the classical aliasing formula \cite[Corollary~1]{xu2016}, cf.~\cite[Theorem~4]{zb2023}. The indices in the sum for $\alpha_k$ lie in distinct blocks $[lQ,(l+1)Q)$, $l\ge1$, and each index $n\ge Q$ occurs in at most one such sum. By the Cauchy--Schwarz inequality, $\alpha_k^2$ is bounded by the product of $\sum_{l\ge1}(lQ)^{-2s}\le\frac{2s}{2s-1}Q^{-2s}$ and the sum of $n^{2s}a_n^2$ over the indices in the expression for $\alpha_k$. For $k=0$, the factor $2$ is offset by the fact that the indices are $2jQ$ and $2\cdot2^{-2s}\le1$. Summing over $k$ proves (c).
\end{proof}

\begin{remark}\label{rem:sampling}
Without an additional assumption on $g$, no method based on the values at the nodes
can guarantee convergence. Indeed, $g_*=\sqrt{2/3}\,p_0+\sqrt{1/3}\,p_{2Q}$
satisfies $\|a\|_2=1$ and vanishes at every node. Thus even exact
measurements cannot distinguish between $\pm g_*$. Yet for $Q>q!$ we have
$\|J^{q}g_*\|_\infty\ge 2^q/(\sqrt{6\pi}\,q!)$ by the identity
$\|J^{q}p_0\|_\infty=\pi^{-1/2}2^q/q!$ and the bound
$\|J^{q}p_n\|_\infty\le c\,2^q/(n-1)$ for $n\ge2$.

Suppose we add a fixed number $b<Q$ of linear measurements of $f$, such as moments.
The functions
\[
 h_0=g_*,\qquad h_k=(p_k+p_{2Q-k})/\sqrt2\quad(1\le k\le b)
\]
all still vanish at the nodes. Their coefficient vectors are orthonormal.
Choose a unit vector $\beta$ in the kernel of the matrix formed by evaluating the additional measurements
on $J^{q}h_0,\dots,J^{q}h_b$. Then $h=\sum_{k=0}^b\beta_k h_k$ has a coefficient vector
of unit norm and yields zero data. Its low-frequency part
$P_\beta=\beta_0\sqrt{2/3}\,p_0+\sum_{k=1}^b\beta_k p_k/\sqrt2$
satisfies $\|J^{q}P_\beta\|_\infty\ge\kappa_{q,b}>0$
by the injectivity of $J$ and the compactness of the unit sphere in $\mathbb R^{b+1}$.
The remainder satisfies
$\|J^q(h-P_\beta)\|_\infty\le\sqrt{b+1}\,c\,2^q/(2Q-b-1)$.
Hence $\|J^{q}h\|_\infty\ge\kappa_{q,b}/2$ for $Q\ge Q_0(q,b)$.

We now give a condition on the tail that suffices for the upper bounds.
Let $q\ge2$, $Q\ge N$, and $\Lambda\ge0$. Suppose that
\[
 \sum_{n\ge Q}n^{2q-1}a_n^2\le \Lambda ^2 .
\]
By Lemma~\ref{lem:sampling}(c) with $s=q-1/2$, we have
\[
 \|\alpha\|_2\le\Bigl(\frac{2q-1}{2q-2}\Bigr)^{1/2}\Lambda N^{1/2-q}\le2\Lambda N^{1/2-q},
\]
so the aliasing error is at most of the same order as the remainder.
In the upper bounds of Theorems~\ref{thm:mixed} and \ref{thm:ends}
and Corollary~\ref{cor:beam}, we may take the total error to be
$\delta=\sqrt\pi\,\sigma+2\Lambda N^{1/2-q}$.
We use the notation introduced at the start of Section~\ref{sec:main}. In Theorem~\ref{thm:mixed}, the additional term $2\Lambda N^{1/2-q}$ is at most $2\Lambda w_j$
for every $j\le m$. Thus including this term increases $r$ and all the $s_j$
by a factor of at most $1+2\Lambda $. The same holds for $h$, since dividing
a feasible $u$ by $1+2\Lambda $ preserves the constraints on $Gu$.
In Corollary~\ref{cor:beam}, the error enters only through the sum $N^{-7/2}+\delta$.
In these two bounds we may therefore take $\delta=\sqrt\pi\,\sigma$
and multiply the constant by $1+2\Lambda $.
The lower bounds for the model with inexact coefficients do not carry over to measurements at the nodes.
\end{remark}

\section{Numerical illustrations}\label{sec:numerics}
\subsection{Sensors for sixfold integration}\label{ssec:num-six}
\begin{figure}[ht]
\centering
\includegraphics[width=0.75\textwidth]{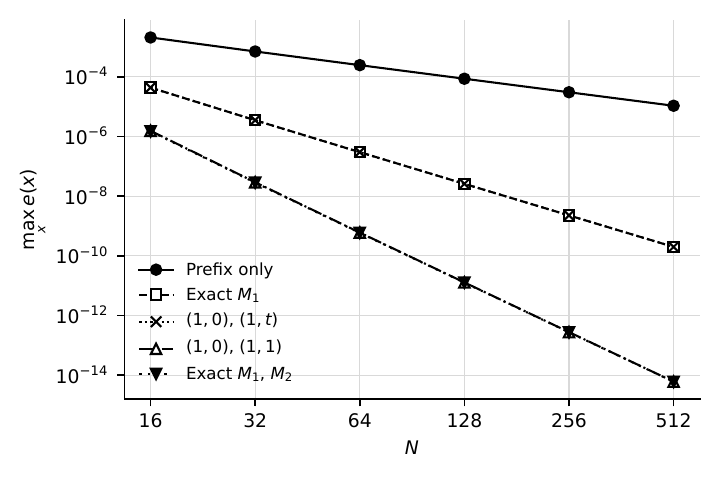}
\caption{Data from Table~\ref{tab:q6} on a logarithmic scale.
The curves for exact $M_1$ and the pair $(1,0)$, $(1,t)$ are indistinguishable at the scale of the figure. The curves for
the pair $(1,0)$, $(1,1)$ and for exact $M_1$, $M_2$ nearly coincide.\label{fig:q6}}
\end{figure}

All numerical extrema below refer to the stated finite grids and truncations. We verified the reported rounding using ball arithmetic (Arb). For $q=6$ and an exact prefix ($\delta=0$), we compare sets of measurements in terms of the
worst-case error of the linear method \eqref{eq:mixed-method}. We consider
five cases involving no additional readings, an exact measurement of $M_1$, the pair $(1,0)$,
$(1,t)$ with $t=N^{-3}$ and $\varepsilon=N^{-6}$, the pair $(1,0)$, $(1,1)$
corresponding to the sensors $L(f^{(5)})$ and $L(f^{(4)})$ with the same tolerance
$\varepsilon=N^{-6}$, and exact measurements of $M_1$ and $M_2$. Let
$b_{\cdot k}=(b_{1k},b_{2k})^{\mathsf T}$ and let $d_i$ denote the $i$th column
of $D$. With an exact prefix, $y_k=a_k$ for $k<N$, and
\[
 Sa-\widehat f(y,z)=\sum_{k\ge N}a_k\bigl(E_k+P(I-DG)b_{\cdot k}\bigr)-PD\eta .
\]
Hence the worst-case error of the method at $x$ is
\[
 e(x)=\Bigl(\sum_{k\ge N}\bigl(E_k(x)+(P(I-DG)b_{\cdot k})(x)\bigr)^2\Bigr)^{1/2}
      +\sum_{i}\varepsilon_i\,|(Pd_i)(x)| .
\]
For the coefficients $b_{jk}$ and functions $E_k$ with $k>2q$, we used the explicit
formulas in the proof of Lemma~\ref{lem:spectral-estimates}. We computed the weights
$D$ by solving \eqref{eq:mixed-dual} exactly with $s_j=w_j$
via vertex enumeration. We truncated the sum to $k<32N$ and maximized over $x$ on the grid of
$1001$ points $x=\cos(\pi l/1000)$. Truncating at $16N$ and doubling the
grid spacing in the angular variable changed the values by at most $1.1\cdot10^{-4}$
in relative terms. Table~\ref{tab:q6} and Figure~\ref{fig:q6} show the results.

\begin{table}[ht]
\centering
\caption{Worst-case error $\mathcal E_N=\max_x e(x)$ of the linear method for $q=6$,
$\delta=0$. The last row gives the slope $\log_2(\mathcal E_{256}/\mathcal E_{512})$.\label{tab:q6}}
\small
\begin{tabular}{rccccc}
\hline
$N$ & prefix only & exact $M_1$ & $(1,0)$, $(1,t)$ & $(1,0)$, $(1,1)$ & exact $M_1$, $M_2$\\
\hline
16  & $2.055\cdot10^{-3}$ & $4.305\cdot10^{-5}$ & $4.306\cdot10^{-5}$ & $1.540\cdot10^{-6}$ & $1.477\cdot10^{-6}$\\
32  & $6.983\cdot10^{-4}$ & $3.475\cdot10^{-6}$ & $3.475\cdot10^{-6}$ & $2.915\cdot10^{-8}$ & $2.815\cdot10^{-8}$\\
64  & $2.431\cdot10^{-4}$ & $2.964\cdot10^{-7}$ & $2.964\cdot10^{-7}$ & $6.030\cdot10^{-10}$ & $5.874\cdot10^{-10}$\\
128 & $8.535\cdot10^{-5}$ & $2.579\cdot10^{-8}$ & $2.579\cdot10^{-8}$ & $1.290\cdot10^{-11}$ & $1.266\cdot10^{-11}$\\
256 & $3.008\cdot10^{-5}$ & $2.263\cdot10^{-9}$ & $2.263\cdot10^{-9}$ & $2.803\cdot10^{-13}$ & $2.765\cdot10^{-13}$\\
512 & $1.062\cdot10^{-5}$ & $1.993\cdot10^{-10}$ & $1.993\cdot10^{-10}$ & $6.136\cdot10^{-15}$ & $6.076\cdot10^{-15}$\\
\hline
slope & $1.50$ & $3.51$ & $3.51$ & $5.51$ & $5.51$\\
\hline
\end{tabular}
\end{table}

The slopes approach $3/2$, $7/2$, $7/2$, $11/2$, and $11/2$, corresponding to
the orders $N^{-3/2}$, $N^{-7/2}$, and $N^{-11/2}$ with no additional
readings, one exact measurement, and two exact measurements, respectively. The ratio of the error to
$N^{-11/2}+h$, where $h$ is the value in \eqref{eq:h}, lies, for every $N$ in the table,
between $0.12$ and $6.2$, in agreement with Theorem~\ref{thm:mixed}.

The error for the pair $(1,0)$, $(1,t)$ is close to that for a single exact measurement of $M_1$.
The second row of $D$ vanishes for this pair. The difference of the readings determines
$M_2$ only to within $2\varepsilon/t=2N^{-3}$, which exceeds
$w_2=N^{-7/2}$. The ratio of the error for this pair to that for the pair $(1,0)$, $(1,1)$
lies between $0.109N^2$ and $0.124N^2$. Thus the nearly
dependent rows cost two orders of convergence. For the well-conditioned pair with
tolerance $N^{-6}$, the error exceeds that for exact moments by at most~$5\,\%$.

\subsection{One additional sensor on a wing}\label{ssec:num-wing}
We estimate the gain numerically for a wing. The spanwise load is measured at relatively few stations. Pressure measurements in \cite[p.~18]{sat2004} were taken at seven spanwise sections, and strain gauges in \cite[p.~1]{mpjhl2019} were installed at five stations. The reported relative errors are on the order of a few percent. They include about $\pm3.5\,\%$ for pressure coefficients and about $\pm1.2\,\%$ for the total lift coefficient \cite[p.~28]{sat2004}, a probable error of about $1\,\%$ for strain-gauge bridges \cite{sah1954}, and a target error below $5\,\%$ for shear force and bending moment \cite[p.~7]{mpjhl2019}.

In the coefficient model, take $\|a\|_2\le1$, $N=7$ and $\delta=\sqrt\pi\,\sigma$ for $\sigma=0.01$ and $0.05$. The scale of $\delta$ is motivated by the bound on the noise component in Lemma~\ref{lem:sampling}(a) for $Q=N$ nodes and $|e_i|\le\sigma$ for a normalized load. Passing from nodal values to coefficients also requires accounting for aliasing (Remark~\ref{rem:sampling}). Actual stations need not coincide with Chebyshev--Gauss nodes.

At $N=7$ the asymptotic bounds in Corollary~\ref{cor:beam} do not quantify the gain. We estimate it by dividing the zero-data radius $R_0$ of Remark~\ref{rem:scale} without the sensor by the radius with the sensor. We retain the first $3200$ modes and maximize the absolute deflection over the points $x=\cos(\pi i/240)$, $0\le i\le240$. At each point we maximize the deflection over loads consistent with zero data. For a single sensor we use numerical minimization over the scalar multiplier for the constraint on its reading.

For each inexact sensor, we set the absolute tolerance to $\sigma$ times the maximum absolute value of the sensor functional on the unit ball of the truncated model. At $\sigma=0.01$ and $\sigma=0.05$, respectively, the error decreases by factors of $6.9$ and $2.8$ for tip deflection, $6.0$ and $2.5$ for tip rotation, $3.6$ and $1.8$ for a bending moment bridge at the root, and only $1.15$ and $1.09$ for a shear force bridge. On the same unit ball an exact tip deflection sensor reduces the error by a factor of about $65$ at $\sigma=0.01$ and $35$ at $\sigma=0.05$.

\subsection{Sensors near an endpoint}\label{ssec:num-ends}
We take $V=V_0$ and one sensor at $x_0=1-d$ that measures $f^{(q-j)}(x_0)$ with tolerance $\varepsilon'$. We compare the zero-data radius with the upper bound of Proposition~\ref{prop:functional}(a), minimized over the set $\mathcal T=\{\mathbf g,\lambda^{\mathrm{tay}}_{(0)},\dots,\lambda^{\mathrm{tay}}_{(j-1)}\}$ formed by the sensor row and its re-centrings from Section~\ref{sec:interior}. The zero-data radius is the supremum of $\|Sa\|_\infty$ over the inputs for which zero data are admissible. By \eqref{eq:zero-data} it is a lower bound for the minimax error. This comparison tests the finite family of Taylor corrections in part (a). The weighted least-squares optimum in part (b) is outside this comparison. All end readings are exact. The six sets of end readings and the error levels are listed below.

\begin{center}
\small
\begin{tabular}{clll}
\hline
Set & $q$, $j$ & exact end readings & $\delta$; $\varepsilon'$\\
\hline
1 & 6, 6 & $f(1)$ & $0,N^{-5},N^{-4}$; $0,N^{-6},N^{-5}$\\
2 & 6, 2 & none & $0,N^{-4}$; $0,N^{-4}$\\
3 & 6, 2 & $M_1^{+}$ & $0,N^{-4}$; $0,N^{-4}$\\
4 & 6, 2 & $M_1$, $M_1^{+}$ & $0,N^{-4}$; $0,N^{-4}$\\
5 & 6, 2 & $M_1$, $M_1^{+}$, $M_2^{+}$ & $0,N^{-5},N^{-4}$; $0,N^{-5},N^{-4}$\\
6 & 8, 3 & $M_1$, $M_2$, $M_1^{+}$, $M_2^{+}$, $M_3^{+}$ & $0,N^{-6}$; $0$\\
\hline
\end{tabular}
\end{center}

We took $N=50,100,200$ ($N=50,100$ for set~6) with all combinations of the listed values of $\delta$ and $\varepsilon'$. In addition, we took $N=400$ with $\delta=0$ for sets 1, 2, 3 and~5, with $\varepsilon'\in\{0,N^{-6}\}$ for set~1 and $\varepsilon'=0$ for the others. The distance is $d=N^{-p}$ with $p\in\{1/2,1,3/2,2,5/2,3\}$ for sets 2--6 and $p\in\{1/2,1,3/2,2,9/4,5/2\}$ for set~1, without $p=9/4$ at $N=400$. We truncated the series at $k=40000$ and maximized over $21$ equally spaced points of $[-1,1]$ together with $x_0$ and~$1$.

For $\delta=0$, the ratio of the radius to $\rho+\min_{\lambda\in\mathcal T}H_V(\lambda,\varepsilon'+t_{\lambda};s)$ had a minimum of approximately $0.1663$ and a maximum of approximately $0.9993$ over the $256$ cases. For $\delta>0$, the ratio of the radius to $\rho+\delta+\min_{\lambda\in\mathcal T}H_V(\lambda,\varepsilon'+t_{\lambda}+\delta\pi_{\lambda};s)$ had a minimum of approximately $5.781\cdot10^{-4}$ and a maximum of approximately $0.9939$ over the $336$ cases. The $20$ smallest ratios for $\delta>0$ occur in set~1 with $\delta=N^{-4}$. In these cases the radius divided by $\delta$ lies between $0.00162$ and $0.00216$, and the denominator divided by $\delta$ lies between $2.60$ and $2.85$.

The re-centring $\lambda^{\mathrm{tay}}_{(0)}$ alone is not enough. In set~5 with $\delta=\varepsilon'=0$, the minimum over $d$ of the ratio of the radius to $\rho+H_V(\lambda^{\mathrm{tay}}_{(0)},t_{\lambda^{\mathrm{tay}}_{(0)}};s)$ falls from $0.049$ at $N=50$ to $0.018$ at $N=200$ and $0.011$ at $N=400$.

\appendix
\refstepcounter{section}\label{app:interior}
\section*{Appendix~A. Proofs of Propositions~\ref{prop:interior} and~\ref{prop:functional}}

First suppose that $p=1$. We write $x_0=\cos\theta_0$, $j$, $\tau_k$, $\tau(a)$, $\mathbf g$, $t_j$ and $\varepsilon'$ for $x_1$, $j_1$, $\tau_{1k}$, $\tau_1(a)$, $\mathbf g_1$, $t_1$ and $\varepsilon'_1$, respectively. Set $\theta_y=3\pi/4$ if $\theta_0\le\pi/2$ and $\theta_y=\pi/4$ otherwise, and let $y=\cos\theta_y$ and $U_y(g)=g(y)-(\Pi g)(y)$. Then $|\theta_0-\theta_y|\ge\pi/4$ and $(\theta_0+\theta_y)/2\in(3\pi/8,5\pi/8]$. For the block $B$ of Lemma~\ref{lem:witnesses}, set
\[
 T_B=\Bigl(\sum_{k\in B}\tau_k^2\Bigr)^{1/2},\qquad
 Y_B=\Bigl(\sum_{k\in B}\bigl(c(A^{q}T_k)(y)\bigr)^2\Bigr)^{1/2}.
\]

\begin{lemma}\label{lem:interior-witnesses}
There exists a constant $C_q$ such that the following statements hold whenever $N\ge N_1=\max\{N_0(q),\,C_q(\sin\theta_0)^{-2j-1}\}$.
\begin{enumerate}
\item[(a)] $c_q(\sin\theta_0)^{j}N^{1/2-j}\le T_B\le t_j\le C_q(\sin\theta_0)^{j}N^{1/2-j}$ and $c_q\rho\le Y_B\le C_q\rho$.
\item[(b)] For any $u\in\mathbb R^{2n}$ and $\mu,\omega\in\mathbb R$, there exists an $a$ supported in $B$ such that $\mathcal M(Sa)=u$, $\tau(a)=\mu$, $U_y(Sa)=\omega$ and
\[
 \|a\|_2\le C_q\Bigl(\max_{i}\frac{\max\{|u_i|,|u_i^{+}|\}}{w_i}+\frac{|\mu|}{T_B}+\frac{|\omega|}{\rho}\Bigr).
\]
\end{enumerate}
The constants $c_q,C_q$ are independent of $x_0$.
\end{lemma}

\begin{proof}
We use the expansion for interior sensors from Section~\ref{sec:interior}.
For $1\le l\le q$ and $k>2q$, we have, uniformly in $\theta\in[0,\pi]$,
\begin{equation}\label{eq:Z-asym}
 (A^l p_k)(\cos\theta)
 =c\,(\sin\theta)^l k^{-l}\cos(k\theta+l\pi/2)+O_q(k^{-l-1}).
\end{equation}
In the product of two such expressions of orders $l,l'$, replacing both factors
by their leading terms introduces an error of $O_q(k^{-l-l'-1})$.
The sum of these errors over $k\ge N$ is bounded in absolute value by $C_q N^{-l-l'}$.
Similarly, for the product of a single such expression with $\beta_i(k)=O_q(k^{-2i})$, the total error
is bounded by $C_q N^{-l-2i}$.
We shall use Abel's estimate. If $v_k\ge0$ is nonincreasing for $k_0\le k\le k_1$ and $\psi\notin2\pi\mathbb Z$, then
\[
 \Bigl|\sum_{k=k_0}^{k_1}v_{k}e^{\mathrm i(k\psi+\varphi)}\Bigr|\le\frac{v_{k_0}}{|\sin(\psi/2)|},
\]
since the partial sums $\sum e^{\mathrm ik\psi}$ are bounded in absolute value by
$1/|\sin(\psi/2)|$. For indices of fixed parity, the phase of the leading term of
$\tau_k$ increases in steps of $2\theta_0$, and $k^{-j}\beta_i(k)$ decreases.
Taking the total error into account, we obtain
\begin{equation}\label{eq:osc1}
 \Bigl|\sum_{k\in B,\ k\equiv\varsigma}\tau_k\beta_i(k)\Bigr|\le\frac{C_{q}N^{-j-2i}}{\sin\theta_0}.
\end{equation}
The product of the leading terms of $\tau_k$ and $c(A^{q}T_k)(y)$ has frequencies
$\theta_0\pm\theta_y$. By our choice of $y$, both are bounded away from $2\pi\mathbb Z$,
so the same Abel estimate with weight $k^{-j-q}$ gives
\begin{equation}\label{eq:osc2}
 \Bigl|\sum_{k\in B}\tau_k\,c(A^{q}T_k)(y)\Bigr|\le C_{q}N^{-j-q}.
\end{equation}

(a) We square \eqref{eq:Z-asym} with $l=j$ and $\theta=\theta_0$.
For both $I=B$ and $I=\{k\ge N\}$, we obtain
\[
 \sum_{k\in I}\tau_k^2
 =\frac{c^2}{2}(\sin\theta_0)^{2j}\sum_{k\in I}k^{-2j}
   +O_q\Bigl(\frac{N^{-2j}}{\sin\theta_0}\Bigr).
\]
Here we have estimated the sum involving $\cos(2k\theta_0+j\pi)$ by Abel summation with weight $k^{-2j}$.
In both cases $\sum_{k\in I}k^{-2j}\asymp_q N^{1-2j}$, so the ratio
of the remainder to the leading term is bounded in absolute value by
$C_q/(N(\sin\theta_0)^{2j+1})$. Our choice of $N_1$ ensures that this bound does not exceed
$1/2$. This proves the estimates for $T_B$ and $t_j$. For $Y_B$ we use the same
argument with $j=q$ and $\sin\theta_y=2^{-1/2}$.

(b) The proof of Lemma~\ref{lem:low-part} applies without change to give $U_y(Sa)=c\sum_{k}a_k(A^{q}T_k)(y)$ whenever $a_k=0$ for $k\le2q$. Let $\chi=(\tau_k)_{k\in B}/T_B$ and $\upsilon=(c(A^{q}T_k)(y))_{k\in B}/Y_B$. Then for $a$ supported in $B$ we have $\tau(a)=T_B\langle a,\chi\rangle$ and $U_y(Sa)=Y_B\langle a,\upsilon\rangle$. Consider the Gram matrix of the vectors $\psi^{\varsigma}_i$ from the proof of Lemma~\ref{lem:ends-witnesses}, together with $\chi$ and $\upsilon$. The block corresponding to the $\psi^{\varsigma}_i$ is bounded below by $\gamma'_{q}I$, and $\chi$ and $\upsilon$ are unit vectors. By \eqref{eq:osc1}, \eqref{eq:osc2} and (a), the entries outside these three diagonal blocks are bounded in absolute value by $C_q/(N(\sin\theta_0)^{j+1})$. For $\langle\psi^{\varsigma}_i,\upsilon\rangle$ we use the same estimate \eqref{eq:osc1} with $\theta_y$. For $N\ge N_1$ the matrix formed by these off-diagonal blocks with zeros on the diagonal blocks has norm at most $\gamma/2$, where $\gamma=\min\{\gamma'_q,1\}$, so the full matrix is bounded below by $\frac{\gamma}{2}I$. It remains to repeat the proof of Lemma~\ref{lem:witnesses}(b) with right-hand sides $\Sigma^{\varsigma}_i/w_i$, $\mu/T_B$, $\omega/Y_B$, where $|\Sigma^{\varsigma}_i|\le\max\{|u_i|,|u_i^{+}|\}$.
\end{proof}

\paragraph{Proof of (b) for $p=1$.}
By \eqref{eq:deriv}, the exact sensor value is $\mathbf g^{\mathsf T}\mathcal M(Sa)+\tau(a)$. Let $N>4q+4$. We construct three inputs for which zero data are admissible and apply \eqref{eq:zero-data} as in the proof of Theorem~\ref{thm:ends}. We replace the functional $U$ used there by $U_y$, which satisfies $|U_y(g)|\le(1+2q)\|g\|_\infty$ and $U_y(S_{V}a)=U_y(Sa)$.

First input. Applying Lemma~\ref{lem:interior-witnesses}(b) with $u=0$, $\mu=0$, $\omega=Y_B$ gives an $a$ supported in $B$ with $\|a\|_2\le C_q$. For the input $a/C_q$, all exact sensor values and the prefix vanish, so $R_V\ge Y_B/((1+2q)C_q)\ge c_q\rho$.

Second input. There exists a unit vector $v_*$ supported in $\{2q+1,\dots,2q+2n+2\}$ such that $\mathcal M(Sv_*)=0$ and $\tau(v_*)=0$, since these conditions give $2n+1$ homogeneous equations in $2n+2$ unknowns. The function $S_{V}v_*=A^{q}\sum_{k}v_{*k}p_k$ is nonzero. Since $A^q$ is injective on a finite-dimensional polynomial space depending only on $q$, we have $\|S_{V}v_*\|_\infty\ge c_q$ with a constant independent of $x_0$. The input $\delta v_*$ gives $R_V\ge c_q\delta$.

Third input. Let $u$ attain $h_V(\varepsilon'+t_j)$ and write $u=u'+u''$ as in the proof of Theorem~\ref{thm:ends}. By Lemma~\ref{lem:ends-witnesses}(b), there exists an $a''$ supported in $\{2q+1,\dots,2q+2n\}$ such that $\mathcal M(Sa'')=u''$ and $\|a''\|_2\le C_q\delta$. Since $|\tau_k|\le1$ for $k>2q$, we have $|\tau(a'')|\le C_q\delta\le C_{q}t_j$. Let $e$ be the point closest to $\mathbf g^{\mathsf T}u$ in the interval $[-\varepsilon',\varepsilon']$. Then $|\mathbf g^{\mathsf T}u-e|\le t_j$. By Lemma~\ref{lem:interior-witnesses}(b), there exists an $a'$ supported in $B$ such that $\mathcal M(Sa')=u'$, $\tau(a')=e-\mathbf g^{\mathsf T}u-\tau(a'')$ and $U_y(Sa')=0$. Lemma~\ref{lem:interior-witnesses}(a) gives $T_B\ge c_{q}t_j$, so $\|a'\|_2\le C_q$. For $a=(a'+a'')/(2C_q)$ with $C_q\ge1$, the exact sensor value is $e/(2C_q)$, the other exact sensor values are $Gu/(2C_q)$, and the prefix has norm at most $\delta$. Hence $R_V\ge\|Vu\|_\infty/(4qC_q)=c_{q}h_V(\varepsilon'+t_j)$.

Together these three estimates give the lower bound in (b). Since $\delta\le t_j$, we have $h_V(\varepsilon'+t_j+\delta)\le2h_V(\varepsilon'+t_j)$, and Proposition~\ref{prop:interior}(a) gives the upper bound.

\paragraph{Proof of (c).}
Set
\begin{equation}\label{eq:kappa}
 \kappa=\min\{1,\kappa_N\},\qquad
 \kappa_N=\min_{|\lambda|=1}\ \max\Bigl\{\sum_{l=1}^{p}\lambda_l\tau_l(a):\ \operatorname{supp}a\subset(2q,N),\ \|a\|_2\le1,\ \mathcal M(Sa)=0\Bigr\},
\end{equation}
so that $\kappa_N$ is the smallest singular value of the map $a\mapsto(\tau_l(a))_{l\le p}$ restricted to this subspace. The quantity $\kappa_N$ is nondecreasing in $N$, and every vector $\mu\in\mathbb R^p$ can be written as $(\tau_l(\zeta))_l$ for some $\zeta$ in the subspace with $\|\zeta\|_2\le|\mu|/\kappa_N$. Suppose that $p=1$. Applying Lemma~\ref{lem:interior-witnesses}(b) with $N_1$ in place of $N$, $u=0$, $\omega=0$ and $\mu=T_{B_1}$ for the block $B_1=[N_1,2N_1)$ and using part (a) of the same lemma, we obtain
\[
 \kappa_N\ge c_q(\sin\theta_0)^{j}N_1^{1/2-j}\ge c_q(\sin\theta_0)^{2j^2+j-1/2}.
\]
We repeat the construction of the third input with $u$ attaining $h_V(\varepsilon'+t_j+\delta)$ and write $\mathbf g^{\mathsf T}u-e=\mu_1+\mu_2$ with $|\mu_1|\le t_j$ and $|\mu_2|\le\delta$. The component $a'$ supported on the block cancels $\mu_1$. To cancel $\mu_2+\tau(a'')$, we use a vector $\zeta$ from \eqref{eq:kappa} with $\|\zeta\|_2\le(1+C_q)\delta/\kappa_N$. The input $a'+a''+\zeta$ has norm at most $C_q/\kappa$, and its prefix has norm at most $C_q\delta/\kappa$. After division by $C_q/\kappa$, zero data are admissible for this input, giving $R_V\ge c_q\kappa\,h_V(\varepsilon'+t_j+\delta)$. The first two inputs remain unchanged. The upper bound follows from Proposition~\ref{prop:interior}(a).

\paragraph{Several sensors.}
The proof extends to $p>1$ with the following changes. The constants now depend on $q$ and $p$. We choose $\theta_y\in[\pi/4,3\pi/4]$ at a distance of at least $\pi/(4(p+1))$ from each distinct $\theta_l$. This is possible because the excluded intervals have total length less than $\pi/2$. In Lemma~\ref{lem:interior-witnesses} we replace $\chi$ by the vectors $\chi_l=(\tau_{lk})_{k\in B}/T_{B,l}$, $l\le p$. Here $T_{B,l}=(\sum_{k\in B}\tau_{lk}^2)^{1/2}$. For sensors at distinct points, we apply \eqref{eq:Z-asym} to both factors. Abel's estimate with frequencies $\theta_l\pm\theta_{l'}$ gives
\[
 |\langle\chi_l,\chi_{l'}\rangle|\le\frac{C_{q,p}}{N(\sin\theta_l)^{j_l}(\sin\theta_{l'})^{j_{l'}}D_{ll'}},\qquad
 D_{ll'}=\min\Bigl\{\sin\frac{|\theta_l-\theta_{l'}|}{2},\ \sin\frac{\theta_l+\theta_{l'}}{2}\Bigr\}.
\]
For orders $j\ne j'$ at the same point $\theta$, the difference frequency is zero.
In the product of the leading terms in \eqref{eq:Z-asym}, the sum over $k\in B$ at frequency
$2\theta$ is $O_q(N^{-j-j'}/\sin\theta)$ by Abel summation. Accounting for the error in replacing
the factors by their leading terms, we obtain
\[
 \sum_{k\in B}\tau_{lk}\tau_{l'k}
 =\frac{c^2}{2}(\sin\theta)^{j+j'}\cos\frac{(j-j')\pi}{2}
   \sum_{k\in B}k^{-j-j'}+O_q\Bigl(\frac{N^{-j-j'}}{\sin\theta}\Bigr),
\]
so after normalization the limiting matrix is the Gram matrix of the normalized functions $\mathrm i^{j}t^{-j}$ on $[1,2]$ with respect to the real inner product. Before normalization the corresponding quadratic form is $\int_1^2\bigl|\sum_j\lambda_j\mathrm i^{j}t^{-j}\bigr|^{2}dt$. It is positive definite by linear independence of the distinct powers of $t^{-1}$. There are only finitely many sets of orders. Thus for $N\ge N_1$ the full Gram matrix is bounded below by $c_{q,p}I$, where $N_1$ depends on $q$, $p$, $\min_l\sin\theta_l$ and the minimum of $D_{ll'}$ over pairs of distinct points, if any.

For the second input there are now $2n+p$ equations, and we take $v_*$ supported in $\{2q+1,\dots,2q+2n+p+1\}$. For the third input we choose $a'$ to realize all the prescribed values $\tau_l(a')$ simultaneously, and the condition $\delta\le\min_{l}t_l$ gives $|\tau_l(a'')|\le C_{q}t_l$. In (c) we cancel the vector $(\mu_{2,l}+\tau_l(a''))_{l\le p}$ of norm at most $C_{q,p}\delta$, and the same lemma gives $\kappa_N\ge c_{q,p}\min_{l}T_{B_1,l}>0$ for the block $B_1$.

\paragraph{An example showing that the term $\delta$ in (c) is essential.}
Let $q=6$, $p=1$, $j=6$ (a sensor measuring $f(x_0)$ with $\varepsilon'=0$), with $x_0$ fixed, $\delta=N^{-4}$ and $V=V_0$. Suppose that we also measure exactly the linear combination $\mathbf g^{\mathsf T}u-N^{-1/4}u_2$, all $M_i$ for $i\ge3$ and all $M_i^{+}$. Then on the set defining $h_{V_0}(\eta)$ we have $u_i=0$ for $i\ge3$, $u^{+}=0$, $\phi_5(x_0)u_1+\phi_4(x_0)u_2=N^{-1/4}u_2$ and $N^{-1/4}|u_2|\le\eta$, so
\[
 h_{V_0}(\eta)\asymp_{x_0}\min\{s_2,\,N^{1/4}\eta\}.
\]
Since $t_6\asymp_{x_0}N^{-11/2}$ and $r\asymp N^{-4}$, we obtain $r+h_{V_0}(t_6)\asymp_{x_0}N^{-4}$ and $r+h_{V_0}(t_6+\delta)\asymp_{x_0}N^{-15/4}$. By (c), where $\kappa$ is bounded below by a positive constant independent of $N$, we have $R\asymp_{x_0}N^{-15/4}$. Thus formula (b) fails without the condition $\delta\le t_j$.

\paragraph{Proof of Proposition~\ref{prop:functional}.}
If $\varepsilon'=\infty$, we may ignore $z'$. Conversely, fixing $z'=0$ restricts any recovery algorithm to the original data without increasing its worst-case error. Thus the minimax error is unchanged. The last constraint in \eqref{eq:H} is vacuous, so both bounds follow from Theorem~\ref{thm:ends}. In the rest of the proof assume $\varepsilon'<\infty$.

Write $\mathcal B a=\mathcal M(Sa)$ and $\mathcal U a=A^q\sum_k a_{k}p_k$, so $S_V=\mathcal U+V\mathcal B$.
Both $\mathcal B$ and $\mathcal U$ are bounded since $J$ maps the weighted $L_2$ space into $C[-1,1]$ and subtracting the mean increases the uniform norm by at most a factor of two.

(a) For any $\lambda$, put $d=\psi-\mathcal B^*\lambda$. The corrected reading
\[
 z'-\sum_{k<N}d_k y_k
 =\lambda^{\mathsf T}\mathcal B a+\eta'+\sum_{k\ge N}d_k a_k-\sum_{k<N}d_k\xi_k
\]
has error at most $\varepsilon'+t_\lambda+\delta\pi_\lambda$ by Cauchy--Schwarz.
Append the row $\lambda^{\mathsf T}$ with this tolerance in Theorem~\ref{thm:ends}. The linear method \eqref{eq:ends-method} gives (a).

(b) At $\lambda_\delta$ we have $t_{\lambda_\delta}+\delta\pi_{\lambda_\delta}\le\sqrt2\,T_\delta$.
Dividing each feasible $u$ by $\sqrt2$ in \eqref{eq:H} therefore gives the upper bound.

\emph{The unavoidable error $r$.}
Even after imposing $\mathcal B a=0$ and $\psi(a)=0$, we can retain many modes whose images are orthogonal.
For $K$ sufficiently large in terms of $q$, take every $(2q+1)$st index in $[K,2K)$.
By the recurrence for $AT_k$, the Chebyshev modes of $A^{q}p_k$ lie in $[k-q,k+q]$, and the coefficient of $p_{k+q}$ is $1/(2^q(k+1)\cdots(k+q))$.
These intervals are disjoint. Thus on the selected coordinates
\[
 \|\mathcal U a\|_{L_2(d\mu)}\ge c_q K^{-q}\|a\|_2,
 \qquad d\mu(x)=\frac{dx}{\sqrt{1-x^2}} .
\]
The two constraints above remove at most $2n+1$ dimensions. For an orthonormal basis $e_1,\ldots,e_D$ of the remaining subspace we have $D\ge c_q K$, hence
\[
 \pi\max_{x\in[-1,1]}\sum_{i=1}^D |(\mathcal U e_i)(x)|^2
 \ge\sum_{i=1}^D\|\mathcal U e_i\|_{L_2(d\mu)}^2\ge c_q K^{1-2q}.
\]
At a maximizing $x$, take a unit combination of the $e_i$ with coefficients proportional to $(\mathcal U e_i)(x)$.
Since $S_V a=\mathcal U a$ on this subspace, taking $K=N$ gives a zero-data input with output norm at least $c_q\rho$.
Taking a fixed $K=K_0(q)$ and multiplying the input by $\delta$ allows its prefix to be cancelled and gives at least $c_q\delta$.
By \eqref{eq:zero-data}, $R_V\ge c_q r$.

\emph{Realizing the moment term.}
Let $D_\delta$ multiply the prefix by $\delta$ and leave the tail unchanged.
Then $a=D_\delta x$ with $\|x\|_2\le1$ has a cancellable prefix even when $\delta=0$.
Boundedness on the prefix and Cauchy--Schwarz on the tail, where $\|A^{q}p_k\|_\infty\le C_q k^{-q}$, give $\|\mathcal U D_\delta\|_{\ell_2\to C}\le C_q r$.
Set $F=\mathcal B D_\delta$. The least-squares objective is $\|D_\delta\psi-F^*\lambda\|_2^2$, so the normal equations give
\[
 D_\delta\psi=F^*\lambda_\delta+e,\qquad e\in\ker F,\qquad \|e\|_2=T_\delta .
\]
Take $u$ attaining $H_V(\lambda_\delta,\varepsilon'+T_\delta;s)$.
The least-norm solution $x$ of $Fx=u$ satisfies $\|x\|_2\le C_q$.
Indeed, for each pair $(u_i,u_i^+)$ prescribe $w_i(u_i,u_i^+)/s_i$ on the tail block and $(u_i,u_i^+)/s_i$ on the fixed prefix block.
Lemma~\ref{lem:ends-witnesses}(a),(b) realizes both vectors at bounded cost, and $D_\delta$ supplies the missing factor $\delta$ on the prefix.

Since $x\perp\ker F$, we have $\psi(D_\delta x)=\lambda_\delta^{\mathsf T}u$.
Adding $v\in\ker F$ with $\|v\|_2\le1$ to $x$ changes this exact sensor value by $\langle e,v\rangle$, which ranges over $[-T_\delta,T_\delta]$ without changing the moments.
By \eqref{eq:H} we can therefore bring the exact sensor value within $\varepsilon'$ of zero, including when $T_\delta=0$.
For a fixed $C\ge1$ depending only on $q$, large enough that $\|x+v\|_2\le C$, the input $a=D_\delta(x+v)/C$ admits zero data and has moments $u/C$. Hence
\[
 R_V\ge\|S_{V}a\|_\infty\ge C^{-1}\|Vu\|_\infty-C_q r .
\]
Together with $R_V\ge c_q r$ this proves (b).
For a point sensor, $Jp_k=Ap_k-(Ap_k)(-1)$, so the formula for $AT_k$ gives $\|Jp_k\|_\infty\le C/k$ for $k\ge2$.
Each further integration costs at most a factor of two. Thus $|\psi_k|=|(J^{j}p_k)(x_0)|\le C_q/k$ for $k\ge1$, uniformly in $x_0$ including both endpoints, and $\psi\in\ell_2$.

\bigskip
\noindent\textbf{Research Methodology and AI Use.}
This research was conducted within LemmaTrace, a
human-directed, model-agnostic framework developed by the author for systematic and
auditable AI-assisted mathematical research. Generative AI models were used for literature
search, novelty assessment, mathematical investigation, exploration of potential
applications, and manuscript preparation, including translation into English.

\medskip
\noindent\textbf{Formal Verification.}
The main theorems were formalized and machine-checked in Lean~4 using Mathlib.
The ancillary files include the proofs of Theorems~\ref{thm:mixed},
\ref{thm:count} and~\ref{thm:ends}, a theorem index (\texttt{THEOREMS.md})
and instructions for reproducing the checks (\texttt{README.md})
with Lean~4.24.0 and Mathlib~v4.24.0.
For the finite grids and truncations in Section~\ref{sec:numerics},
we checked the rounding of the numerical results separately using ball arithmetic.

\end{document}